\documentclass[11pt,a4paper]{amsart}
\usepackage[T1]{fontenc}
\usepackage{lmodern,mathrsfs,amsmath,amssymb,amsthm,mathtools,booktabs,array}
\usepackage[expansion=false]{microtype}
\usepackage[margin=24mm]{geometry}
\usepackage[hidelinks,pdfauthor={Haibo Chen, Yucai Su, Henan Wu, Yukun Xiao},pdftitle={Conformal Tensor Products, Diagonal Jets and One-Sided Schur-Weyl-Type Duality}]{hyperref}
\allowdisplaybreaks[1]
\newtheorem{mainthm}{Theorem}

\newtheorem{theorem}{Theorem}[section]
\newtheorem{lemma}[theorem]{Lemma}
\newtheorem{proposition}[theorem]{Proposition}
\newtheorem{corollary}[theorem]{Corollary}
\theoremstyle{definition}
\newtheorem{definition}[theorem]{Definition}
\newtheorem{example}[theorem]{Example}
\theoremstyle{remark}
\newtheorem{remark}[theorem]{Remark}
\newcommand{\C}{\mathbb C}
\newcommand{\beq}{\mathbf e}
\newcommand{\eps}{\varepsilon}
\newcommand{\Dens}{\mathcal D}
\newcommand{\bnd}{\kappa}
\newcommand{\Vir}{\mathrm{Vir}}
\newcommand{\Sym}{\operatorname{Sym}}
\newcommand{\Hom}{\operatorname{Hom}}
\newcommand{\End}{\operatorname{End}}
\newcommand{\Mat}{\operatorname{Mat}}
\newcommand{\Span}{\operatorname{span}}
\newcommand{\id}{\mathrm{id}}
\newcommand{\gr}{\operatorname{gr}}
\newcommand{\rank}{\operatorname{rank}}
\newcommand{\op}{\mathrm{op}}
\newcommand{\cA}{\mathcal A}
\newcommand{\one}{\mathbf 1}
\newcommand{\arxiv}[1]{\href{https://arxiv.org/abs/#1}{arXiv:\nolinkurl{#1}}}
\newcommand{\pp}{\partial}
\newcommand{\ot}{\otimes}
\newcommand{\la}{\lambda}
\newcommand{\D}{\Delta}
\newcommand{\bfla}{\boldsymbol{\lambda}}
\newcommand{\Z}{\mathcal Z}
\newcommand{\Q}{\mathcal Q}
\newcommand{\Wit}{\mathfrak w}
\newcommand{\cS}{\mathcal S}
\newcommand{\Ext}{\operatorname{Ext}}
\newcommand{\bd}{\mathbf d}
\newcommand{\Res}{\operatorname{res}}
\newcommand{\bA}{\overline{\mathcal A}}
\newcommand{\ann}{\operatorname{Ann}}
\newcommand{\coef}[1]{L_{[#1]}}
\newcommand{\Del}{\mathsf D}
\newcommand{\vf}{\mathsf V}
\newcommand{\fall}[2]{(#1)_{\underline{#2}}}
\newcommand{\hwt}{\mathcal H}
\newcommand{\cb}{c_r}
\newcommand{\weightgroup}{G_{\bd}}

\numberwithin{equation}{section}
\newtheorem*{auxthm}{Theorem}
\newcommand{\radc}{\operatorname{rad}}
\newcommand{\coinv}{\mathsf C}
\newcommand{\core}{\operatorname{core}}
\newcommand{\cF}{\mathcal F}
\newcommand{\cI}{\mathcal I}
\newcommand{\cJ}{\mathcal J}
\newcommand{\uu}{\boldsymbol{u}}
\newcommand{\vv}{\boldsymbol{v}}
\newcommand{\Pro}{\operatorname{Pro}}
\newcommand{\colim}{\operatorname*{colim}}
\newcommand{\fr}{\mathcal C}

\title[Conformal tensor products and diagonal jets]{Conformal Tensor Products, Diagonal Jets\\ and One-Sided Schur--Weyl-Type Duality}

\author{Haibo Chen}
\address[Haibo Chen]{School of Science, Jimei University, Xiamen 361021, China}
\email{hypo1025@jmu.edu.cn}
\author{Yucai Su}
\address[Yucai Su]{School of Science, Jimei University, Xiamen 361021, China}
\email{yucaisu@jmu.edu.cn}
\author{Henan Wu}
\address[Henan Wu]{School of Mathematics and Statistics, Shanxi University, Taiyuan 030006, China}
\email{wuhenan@sxu.edu.cn}
\author{Yukun Xiao}
\address[Yukun Xiao]{School of Mathematics and Statistics, Qingdao University, Qingdao 266071, China}
\email{ykxiao@qdu.edu.cn}
\date{}

\begin{document}
\begin{abstract}
We compute the endomorphism algebras of two conformal tensor
products of rank-one Virasoro modules of weights $d_i$.
For the product filtered by relative translations we obtain the
opposite of the diagonal jet centralizer at $d_i$. For the product
representing polynomial intertwiners we obtain the jet centralizer
at $1-d_i$.
For $r\ge3$ identical factors of general weight, both products
satisfy a one-sided Schur--Weyl-type duality. The symmetric group
algebra acts faithfully from order $\binom r2$ and gives the full
conformal endomorphism algebra from order $\binom{r+1}2+1$.
The reverse commutant strictly contains the closed action algebra.
The Specht multiplicity modules are reducible and indecomposable
in the stable range. We also recover natural transformations between
polynomial intertwiner functors from a single pair of finite orders.
\end{abstract}
\maketitle

\section{Introduction and main results}\label{sec:intro}
Two free rank-one conformal modules have a tensor product over $\C$
of infinite rank over the translation ring. Bounding relative
translations or representing polynomial intertwiners of bounded
degree gives finite modules. For identical rank-one Virasoro factors
these have equal ranks but can have different centralizers. When do
permutations span all conformal endomorphisms?

In classical Schur--Weyl duality the two action algebras are mutual
commutants~\cite[Lecture 6]{FH}. Here the duality is one-sided.
For identical factors of general weight the commutant of translation
and the action coefficients is the permutation algebra in the stable
range. Its commutant strictly contains the closed action algebra
for every order $k\ge2$. Theorem~\ref{cor:reflected} describes
the multiplicity modules in both products.

For three copies of a general rank-one Virasoro module, both centralizers have dimensions
\[
                  1,\quad 5,\quad 11,\quad 15,\quad 15,\quad 9,\quad 9,\quad 6
\]
in orders zero through seven. The group algebra of $S_3$ acts
faithfully at order three. Every endomorphism at that order extends
uniquely to order four. Only a nine-dimensional subspace extends to
order five. At order seven only linear combinations of permutations
remain (Example~\ref{ex:three}).

The common calculation takes place on tensor products of polynomial
densities. Every equivariant endomorphism descends to the jets along
the small diagonal by \eqref{eq:descent}. Lifting it from one order
to the next requires control of generators and relations. We bound
their degrees uniformly in the weights. For a general common weight,
the Vandermonde determinant accounts for faithfulness and the first
Newton relation gives the exact stable order.

\subsection{Finite determination}
The Lie algebra $\Wit=\C[t]\pp_t$ acts on polynomial densities
$\Dens_d=\C[t]$ by $(f\pp_t)g=fg'+df'g$. For $\bd\in\C^r$ set
$\Q_{\bd}=\bigotimes_i\Dens_{d_i}=\C[x_1,\ldots,x_r]$ and $D=\sum_i d_i$.
Write
\begin{equation}\label{eq:density}
 \vf_f^{\bd}=\sum_i\big(f(x_i)\pp_{x_i}+d_i f'(x_i)\big),
 \qquad V_m^{\bd}=\vf_{t^{m+1}}^{\bd}\quad(m\ge-1).
\end{equation}
We suppress $\bd$ when the weights are fixed and write $\Q_j$ for the
homogeneous component of degree $j$. Throughout, $r\ge1$ and
$k\in\mathbb N=\{0,1,\ldots\}$. For fixed $r$, a statement about a
general common weight holds outside a finite subset of $\C$.

The derivation part of \eqref{eq:density} sends $x_i-x_j$ to
$f(x_i)-f(x_j)$. Hence all powers of the small diagonal ideal
$I_r=(x_i-x_r:i<r)$ are invariant. Put $I_1=0$ and
\[
 J_k(\bd)=\Q_{\bd}/I_r^{k+1},\qquad
 \mathscr E_k(\bd)=\End_{\Wit}J_k(\bd),\qquad
 \mathscr E_\infty(\bd)=\End_{\Wit}\Q_{\bd}.
\]
There are two natural maps to the jet centralizer. The first is
induced by descent and the second, for equal weights, by permutation
of the factors.
\[
 \mathscr E_\infty(\bd)\longrightarrow\mathscr E_k(\bd),
 \qquad
 \C[S_r]\longrightarrow\mathscr E_k(\D,\ldots,\D).
\]
Write $\tau_r(\bd)$ and $K_r(\D)$ for the least integers $a\ge0$
such that the first and second maps, respectively, are isomorphisms
for all $k\ge a$. We assign the value $\infty$ if no such integer
exists. For example,
Theorem~\ref{thm:twoexact} gives $\tau_2(0,0)=3$ and $K_2(0)=\infty$.

\begin{mainthm}\label{main:A}
For every $\bd\in\C^r$ one has $\tau_r(\bd)\le\bnd_r=(r+1)(r+2)$.
The algebra $\mathscr E_\infty(\bd)$ is finite-dimensional and its
dimension is upper semicontinuous in $\bd$. A single polynomial matrix
defines the jumping loci. On each constant-rank stratum the algebras
form a vector bundle with regular multiplication.
\end{mainthm}

Let $L=t^2\C[t]\pp_t$, graded by $\deg(t^{m+1}\pp_t)=m$.
With $\beta_r=r^2-r+1$ for $r\ge1$ we prove
\begin{equation}\label{eq:twobounds}
 H_0(L,\Q_{\bd})_j=0\quad(j>\beta_r),\qquad
 H_1(L,\Q_{\bd})_j=0\quad(j>\bnd_r).
\end{equation}
Above degree $\beta_r$ there
are no new generators, so an extension, if it exists, is unique.
Above degree $\bnd_r$ there are no new relations, so an extension
always exists. To obtain the second bound we represent a one-chain
by a polynomial in $r+1$ variables.

\begin{auxthm}
For every $\bd\in\C^r$ we have
\[
 \sum_{\mu\in\C}\dim\Hom_{\Wit}(\Q_{\bd},\Dens_\mu)\le(r+1)! .
\]
Every nonzero intertwiner from $\Q_{\bd}$ to $\Dens_\mu$ is a
differential operator of order $\mu-D$, with $0\le\mu-D\le\beta_r$.
\end{auxthm}
Corollary~\ref{cor:operators} identifies the space of symbols with the
graded dual of $H_0$ in \eqref{eq:twobounds}. After rescaling, the symbol equations at a common weight $\D$
specialize at $\D^{-1}=0$ to the harmonic equations for $S_r$.
Theorem~\ref{thm:harmonic} shows that for a general common weight the
graded character agrees with that of the coinvariant algebra for
$r\le5$. For $r=6$ the only difference is the loss of one copy of
$S^{(3,2,1)}$ in degree eleven. The total dimension drops from $720$
to $704$.

\subsection{Intertwiners of density modules}
Use $\sigma x_i=x_{\sigma(i)}$ and $(\sigma\bd)_i=d_{\sigma^{-1}(i)}$.
Put $\weightgroup=\{\sigma\in S_r:\sigma\bd=\bd\}$,
$Z=\{i:d_i=0\}$ and $\partial_Z=\prod_{i\in Z}\pp_{x_i}$.
Write $\bd^+$ for the tuple obtained by replacing every zero in $\bd$
by one. Differentiation $\Dens_0\to\Dens_1$ in the slots in $Z$ gives
a surjective intertwiner $\partial_Z:\Q_{\bd}\to\Q_{\bd^+}$.

\begin{mainthm}\label{main:B}
Let $\bd\in\C^r$, $\beq\in\C^s$, $r\le s$, and assume that
$e_i\ne0$ for every $i$. Then
\begin{equation}\label{eq:rigidity}
 \Hom_{\Wit}(\Q_{\bd},\Q_{\beq})=
 \begin{cases}
 0,&r<s,\\[2pt]
 \displaystyle\bigoplus_{\sigma\bd^+=\beq}
                  \C\,\sigma\partial_Z,&r=s .
 \end{cases}
\end{equation}
In particular, $\mathscr E_\infty(\bd)=\C[\weightgroup]$ whenever
every $d_i$ is nonzero. For arbitrary complex weights, two tensor
products are isomorphic if and only if their weight multisets agree.
\end{mainthm}

The hypothesis $r\le s$ is essential. For example, restriction to
the diagonal gives a nonzero map $\Q_{\bd}\to\Dens_D$ for every
$r$. Theorem~\ref{thm:effective} treats maps between finite jets.

\subsection{Zero weights and integral operators}
Differentiation from $\Dens_0$ to $\Dens_1$ has kernel $\C$. In a
tensor product with at least two factors, integration in one variable
with another variable as the lower limit gives an equivariant right
inverse. Write $0^p$ and $1^a$ for tuples of zeros and ones.

\begin{mainthm}\label{main:C}
Let $\bfla$ be a tuple of $n\ge1$ nonzero weights. Put
$A=\mathscr E_\infty(\bfla,0^p)$, $J=\radc A$,
$m_a=\binom pa$ and $G_a=G_{(\bfla,1^a)}$. Then
\[
 \Q_{(\bfla,0^p)}\simeq\bigoplus_{a=0}^p
          \Q_{(\bfla,1^a)}^{\oplus m_a},\qquad
 A/J\simeq\prod_{a=0}^p\Mat_{m_a}(\C[G_a]).
\]
Ordering the summands by increasing $a$ makes $A$ block upper
triangular. Its radical consists of the strictly upper triangular
block matrices in $A$.
The least $h\ge1$ with $J^h=0$ is $p+1$ for $n\ge2$ and $\max(1,p)$ for $n=1$.
\end{mainthm}
Corollary~\ref{cor:purezero} treats the case in which all weights
vanish. When the only weights are zero and one, integration also
gives the maps to shorter products.

\begin{mainthm}\label{main:D}
For any two tuples with entries in $\{0,1\}$, the intertwiners have a
basis obtained by partial differentiation, evaluation at endpoints and
integration over ordered regions. If the source has $u$ ones and $p$
zeros and the target has length $s\ge2$ with $n$ ones, the dimension is
\[
 \sum_{\substack{0\le b\le p\\m=u+b\ge n}}\binom pb\,m!
                 \binom{m-n+s-2}{m-n}.
\]
For $s=1$ use $\one_{m=n}$ in place of the last binomial.
\end{mainthm}
For instance, $\dim\mathscr E_\infty(0,0,0)=49$.
Section~\ref{sec:mixed} gives a signed shuffle formula for composition
and describes the radical powers in terms of differences of lengths.

\subsection{Faithfulness and stabilization}
For $\D\ne0$, Theorem~\ref{main:B} gives
$K_r(\D)=\tau_r(\D,\ldots,\D)$. For $\D=0$ and $r\ge2$, the map
$p\mapsto p(x_1,\ldots,x_1)$ commutes with all vector fields and
sends $x_1\cdots x_r$ to $x_1^r$. No linear combination of permutations
does this. By Theorem~\ref{main:A}, $K_r(0)=\infty$.

Write $\cb=\binom r2$.

\begin{mainthm}\label{main:E}
For any common weight the group algebra acts faithfully exactly when
$k\ge\cb$. For $r\ge3$ and $\cb\le k\le\cb+r$,
\[
 \dim\mathscr E_k(\D,\ldots,\D)\ge
       r!-1+\binom{\cb+r-2}{r-2}>r!.
\]
For a general common weight the first inequality is an equality at
$k=\cb+r$, where the Jacobson radical is square-zero of dimension
$\binom{\cb+r-2}{r-2}-1$, and
\begin{equation}\label{eq:gap}
 K_r(\D)=\cb+r+1=\binom{r+1}{2}+1\qquad(r\ge3).
\end{equation}
For $\D\ne0$, $K_2(\D)=1$ except at $-1/2,-2/3$, where it is
four and five, respectively. For $\D\ne0$, $K_3(\D)=7$ except at the
five roots of $(4\D+5)(2\D+3)(6\D^3+4\D^2-2\D-1)$, where it is eight.
At zero, $\tau_3(0,0,0)=10$.
\end{mainthm}

The Vandermonde determinant spans the first copy of the sign
representation, in degree $\cb$. For a general common weight an
endomorphism at this order can send the Vandermonde determinant to
any translation-invariant form of degree $\cb$. The positive modes
determine the images of its descendants for the next $r$ orders
without restricting that initial choice.

The first restriction arises in degree $\cb+r+1$. After rescaling,
the positive modes specialize to multiplication by power sums. The
first Newton relation among these sums has degree $r+1$. Dividing the
corresponding operator expression by the deformation parameter before
specializing gives a derivation $Y$. In Section~\ref{sec:range} we prove
\[
 \{u\in\End_{\Q^{S_r}}(\Q):uY=Yu\}=\C[S_r].
\]
This identity gives the upper bound in \eqref{eq:gap}.

\subsection{Two conformal tensor products}
Put $H=\C[\pp]$. For modules of a Lie conformal algebra $R$ that
are finite over $H$, choose finite generating spaces. In the ordinary
tensor product, translation is $T=\sum_i\pp_i$. Let $F_k$ be the
$\C[T]$-span of generator tensors and their translates of total order
at most $k$, and $\cF_k$ its largest stable submodule. For rank-one
Virasoro factors $M_{d,a}=Hv$, $L_\la v=(\pp+a+d\la)v$, with the
generator lines as frames, $\cF_k=F_k$ and $F_k^\circ\simeq J_k(\bd)$
by Theorem~\ref{thm:jets}.

In a binary polynomial intertwiner with target $Q$, translations in
the two inputs act on $Q[\la]$ by $-\la$ and $\pp_Q+\la$. In arity
$r\ge2$ there are $r-1$ independent parameters. Write $\cJ_k$ for
the module representing intertwiners of degree at most $k$ on the
generators. Its inverse system $\cJ$ represents all polynomial
intertwiners on finite targets. We reserve $J_k$ for the jet quotient.

\begin{mainthm}\label{main:F}
Let $\mathbf M=(M_{d_i,a_i})_{i=1}^r$, $r\ge2$, with the generator
lines as frames. Set $\mathbf b=(1-d_1,\ldots,1-d_r)$ and let $\fr$
denote the category of finite $\Vir$-modules. There are compatible
algebra isomorphisms
\[
 \End_{\Vir}\cJ_k(\mathbf M)\simeq\mathscr E_k(\mathbf b),
 \qquad
 \End_{\Pro(\fr)}\cJ(\mathbf M)\simeq\mathscr E_\infty(\mathbf b).
\]
The least $a$ for which the projection from the pro-endomorphism
algebra to $\End_{\Vir}\cJ_k(\mathbf M)$ is an isomorphism for all
$k\ge a$ is $\tau_r(\mathbf b)$. The representing module
$\cJ_k(\mathbf M)$ is free over $H$ of rank $\binom{k+r-1}{r-1}$.
\end{mainthm}

The filtered product retains the action on a submodule, which makes
the quiver calculation possible. The representing product permits
substitution and comparison of operations with different inputs.
\begin{center}\small
\begin{tabular}{@{}p{.18\linewidth}p{.355\linewidth}p{.385\linewidth}@{}}
\toprule
& Filtered product $\cF_k$ & Representing product $\cJ_k$\\
\midrule
Change of order & Inclusions into higher orders & Quotients onto lower orders\\
Input data & Frame-preserving maps at fixed order
 & Frame-independent in the pro-category\\
Composition & Unital at fixed order with the flags of Theorem~\ref{thm:mono}
 & Associative in the pro-category, with no unit\\
Limitation & The stable part can vanish
 & A torsion input kills the product in arity at least two\\
\bottomrule
\end{tabular}
\end{center}
For three copies of $M_{1,a}$ the stable dimensions are $6$ for
$F_k$ and $49$ for $\cJ_k$. Even on free inputs the comparison by
conformal duality may lose torsion (Example~\ref{ex:torsion}).
Theorem~\ref{thm:nat} recovers natural transformations between
intertwiner functors from maps of finite jets.

\subsection{Related work}
Sam, Snowden and Tosteson~\cite{SST} study polynomial representations
of Witt algebras, and Conley and Martin~\cite{CM} study
annihilators of individual density modules. Feigin, Kanel-Belov and
Khoroshkin prove finite-dimensionality of homology in each degree
\cite[Theorem 5.1]{FKK}. We adapt their restriction to hyperplanes
to obtain the explicit bounds in \eqref{eq:twobounds}. Their construction
with paired and single variables also lets us compare the action of
a fixed element of the enveloping algebra on products of different
lengths.

The equations for symbols of invariant differential operators
\cite{Gro,Bou,DMS} relate harmonic polynomials~\cite{Nis,BGW} to the
rational hit problem~\cite{Dot}. Dotsenko observes that the dimension
for the density deformation differs from $6!$ in six variables
\cite[Remark 21]{Dot}. Theorem~\ref{thm:harmonic} locates the
discrepancy in a single degree and identifies the missing irreducible
representation.

We follow Cheng and Kac~\cite{CK} and Cheng, Kac and Wakimoto~\cite{CKW}
for conformal modules and Bakalov, D'Andrea and Kac~\cite{BDK} for
multilinear operations. The question of a universal tensor product
also appears in the withdrawn preprint~\cite{Lib}. Our construction
in Sections~\ref{sec:intertwine} and~\ref{sec:comparison} uses
polynomial intertwiners throughout. For intertwining maps into
completions in vertex algebra theory, see Huang, Lepowsky and
Zhang~\cite{HLZ3,HLZ8}.

Sections~\ref{sec:sing}--\ref{sec:mixed} prove
Theorems~\ref{main:A}--\ref{main:D}. The quiver in Section~\ref{sec:blocks}
describes individual orders. Sections~\ref{sec:range}
and~\ref{sec:exception} prove Theorem~\ref{main:E}, and
Sections~\ref{sec:intertwine} and~\ref{sec:comparison} return to
conformal products.

\section{Diagonal jets and filtered conformal products}\label{sec:finite}

\subsection{Descent to the diagonal}
Set $y_i=x_i-x_r$ for $i<r$ and $t=x_r$. In these coordinates
$V_{-1}=\pp_t$ and $V_0$ is the total Euler operator plus $D$.
For $j\ge a$ we have
\begin{equation}\label{eq:descent}
 (I_r^a)_j=\ker\big(V_{-1}^{\,j-a+1}|_{\Q_j}\big).
\end{equation}
Indeed both sides consist of forms of $t$-degree at most $j-a$.
For $j<a$ the ideal component vanishes. An endomorphism commuting
with $V_0$ preserves degree, and commutation with $V_{-1}$ then
preserves each kernel in \eqref{eq:descent}. The same description
holds in a jet after truncation in the $y_i$. This gives the algebra
maps $\mathscr E_\infty\to\mathscr E_k\to\mathscr E_{k-1}$ for $k\ge1$.

\subsection{Relative translations}
Let $R$ be a Lie conformal algebra over $\C$ and $M_1,\ldots,M_r$
finite $R$-modules. All unmarked tensor products are over $\C$.
The bracket takes values in $R[\la]$ and satisfies sesquilinearity,
conformal skew-symmetry and the Jacobi identity. On an $R$-module
$M$ the operations $a_\la u\in M[\la]$ satisfy
\[
 (\pp a)_\la u=-\la a_\la u,\quad
 a_\la(\pp u)=(\pp+\la)a_\la u,\quad
 a_\la(b_\mu u)-b_\mu(a_\la u)=[a_\la b]_{\la+\mu}u .
\]
Morphisms are $H$-linear and intertwine the actions. On
$\mathcal T=\bigotimes_i M_i$, translations add to $T=\sum_i\pp_i$,
and $a_\la$ acts as the sum of the actions on the individual factors.
The translation law follows by commuting $a_\la$ past $T$. In the
Jacobi identity, terms acting on distinct factors cancel.

For two free modules of rank one, $Hu\ot Hv=\C[T,\pp_1](u\ot v)$
already has infinite rank over $H$. The action need not descend to
the tensor product over $H$. Indeed, modulo the balancing relations,
$a_\la(\pp u\ot v-u\ot\pp v)$ is $\la(a_\la u\ot v-u\ot a_\la v)$,
which need not vanish.

\begin{definition}\label{def:F}
A \emph{frame} of $M_i$ is a finite-dimensional subspace
$W_i\subset M_i$ such that $HW_i=M_i$. For $k\ge0$ put
\[
 F_k=\sum_{|\nu|\le k}\C[T]\,\pp_1^{\nu_1}\cdots\pp_r^{\nu_r}
             (W_1\ot\cdots\ot W_r),\qquad
 \cF_k=\core_R(F_k)=\sum_{\substack{U\subset F_k\\ U\text{ an }R\text{-submodule of }\mathcal T}} U .
\]
The \emph{truncated product of relative order $k$} is $\cF_k$,
the largest $R$-submodule contained in $F_k$. Thus $\cF_k=F_k$
whenever $F_k$ is stable.
\end{definition}

\begin{proposition}\label{prop:bound}
The module $\cF_k$ is finite and its $H$-rank is at most
$\binom{k+r-1}{r-1}\prod_i\dim_\C W_i$. It is functorial for
frame-preserving maps and equivariant under relabelling the factors.
\end{proposition}
\begin{proof}
Eliminate $\pp_r$ using $\pp_r=T-\sum_{i<r}\pp_i$. The remaining
monomials of degree at most $k$, applied to basis tensors of the
frames, generate $F_k$ over $\C[T]$ and give the stated bound.
Since $\C[T]$ is Noetherian, the submodule $\cF_k\subseteq F_k$
is finitely generated. Both frame-preserving maps and permutations carry stable
submodules to stable submodules.
\end{proof}

The choice of frames matters even for two copies of $H$ with zero
action. Enlarging the first frame from $\C$ to $\Span\{1,\pp\}$
doubles the rank at order zero. Functoriality under all endomorphisms
of the first factor would force a submodule containing $f\ne0$ to
contain every $\pp_1^j f$ for $j\ge0$. These elements are linearly
independent over $\C[T]$.

\subsection{A tensor product at fixed order}
Fix $k$ and a linear map $\chi:R\to\C[\la]$ satisfying
$\chi(\pp a)=-\la\chi(a)$. Equip $M$ with nested finite-dimensional spaces
$B_0\subseteq\cdots\subseteq B_k$ such that $HB_k=M$,
$\pp B_i\subseteq B_{i+1}$ for $i<k$, and
\begin{equation}\label{eq:symbol}
     (a_\la-\chi(a)\pp)B_i\subseteq B_i[\la]\qquad(0\le i\le k).
\end{equation}
Module morphisms in this category preserve every step. The same $\chi$ is used on all objects.

\begin{theorem}\label{thm:mono}
In this category a symmetric monoidal product is given by
\[
 U_i=\sum_{p+q\le i}B_p\ot W_q,\qquad
 (M,B_\bullet)\odot(N,W_\bullet)=(\C[T]U_k,U_\bullet).
\]
The unit is the one-dimensional module with zero action, zero translation
and constant filtration. If $B_i=\sum_{j\le i}\pp^j B_0$ on every input,
the $r$-fold product has underlying module $F_k$ of Definition~\ref{def:F}.
\end{theorem}
\begin{proof}
On $B_p\ot W_q$ the two operators in \eqref{eq:symbol} add to
$a_\la-\chi(a)T$, so their sum preserves $U_i$. We have
$TU_i\subseteq U_{i+1}$ for $i<k$, and sesquilinearity gives
stability of $\C[T]U_k$. Both parenthesizations of a triple product
give the filtration $\sum_{p+q+s\le i}B_p\ot W_q\ot Z_s$ inside the
ordinary tensor product. Its associativity, symmetry and unit maps
therefore restrict to the filtered products and satisfy the coherence
identities. Expanding the filtrations generated in degree zero gives
the last assertion.
\end{proof}

\subsection{Rank-one Virasoro factors}\label{sec:rank}
Let $\Vir=HL$ with $[L_\la L]=(\pp+2\la)L$.
Here $L$ denotes the conformal generator. For $d,a\in\C$ put
\begin{equation}\label{eq:modules}
  M_{d,a}=Hv,\qquad L_\la v=(\pp+a+d\la)v.
\end{equation}
For \eqref{eq:modules}, take $\chi(L)=1$ and
$B_i=\sum_{j\le i}\C\pp^jv$. These satisfy \eqref{eq:symbol} since
$(\pp+\la)^j(\pp+a+d\la)-\pp^{j+1}$ has $\pp$-degree at most $j$.
The line $\C v$ is independent of the choice of generator. For three
factors the product at order one has rank three. Assigning degree
zero to both generators of the first pair before adjoining the third
factor would give rank four.

The nontrivial finite simple $\Vir$-modules are \eqref{eq:modules}
with $d\ne0$~\cite{CK,CKW}. We also allow $d=0$, when
$(\pp+a)M_{0,a}\simeq M_{1,a}$ is proper. For a trivial simple
$\C_b$ ($\pp=b$) the ordinary $r$-fold tensor product is $\C_{rb}$.
Use $\Z=\C[z_1,\ldots,z_r]$ with $z_i=\pp_i+a_i$,
$A=\sum_i a_i$ and $X=\sum_i z_i=T+A$. Then
\begin{equation}\label{eq:polynomial}
 L_\la f(z)=\sum_i (z_i+d_i\la)f(z+\la e_i).
\end{equation}
In particular $L_\la(g(X)f)=g(X+\la)L_\la f$. Write $P=\C^r$,
$e=\sum_i e_i$, $y_c=\sum_i c_i z_i$ for $c\in P$, and
$\ell(c)=\sum_i d_i c_i$. Thus $y_e=X$ and $\ell(e)=D=\sum_i d_i$.

\begin{proposition}\label{prop:gr}
For every $k\ge0$,
\begin{align}
 F_k&=\bigoplus_{\substack{b\in\mathbb N^{r-1}\\|b|\le k}}
           \C[X]z_1^{b_1}\cdots z_{r-1}^{b_{r-1}},&
 \rank_H F_k&=\binom{k+r-1}{r-1},\label{eq:rank}\\
 F_j/F_{j-1}&\simeq M_{D+j,A}\ot\Sym^j(P/\C e) \quad(j\ge0),\qquad F_{-1}=0 .
 \label{eq:graded}
\end{align}
Each $F_k$ is stable. The isomorphism \eqref{eq:graded} is equivariant
for the subgroup preserving $\bd$, acting by permutation of the shifted
variables.
\end{proposition}
\begin{proof}
Eliminate $z_r$ using $X$. On a monomial of relative degree $j$,
the unshifted part of \eqref{eq:polynomial} gives $(X+D\la)f$
and the first shifts multiplied by $z_i$ give $j\la f$.
Everything else has lower relative degree. Since $y_e=X$ has relative
degree zero, the symbols freely generate $\Sym(P/\C e)$.
\end{proof}

In the original coordinates a permutation preserving $\bd$ sends
$\pp_i$ to $\pp_{\sigma(i)}+a_{\sigma(i)}-a_i$. If none of
$D,\ldots,D+k$ vanishes, distinct layers have no isomorphic simple
constituents. Every endomorphism of a rank-one constituent is scalar,
since its polynomial multiplier satisfies $f(\pp+\la)=f(\pp)$. Hence
$\End_{\Vir}(\gr F_k)\simeq\prod_{j=0}^k
\Mat_{\binom{r+j-2}{j}}(\C)$ for $r\ge2$.
Lifting such maps to $F_k$ also requires compatibility with
the extensions between layers.

\begin{remark}
For free rank-one factors all with zero action one gets
$\End_{\Vir} F_k=\Mat_m(\C[T])$, $m=\rank_H F_k$,
with commutant $\C[T]$ by the matrix units. If such factors
are mixed with \eqref{eq:modules}, $L_0$ multiplies by the sum
of the active $z_i$, independent of $T$. Its powers on every
nonzero polynomial have unbounded relative degree, so $\cF_k=0$.
\end{remark}

\subsection{Graded transposition and the small diagonal}
Return to $\Q=\Q_{\bd}$ and $I=I_r$ from the introduction. The
bracket is $[\vf_f,\vf_g]=\vf_{fg'-gf'}$. In particular,
$[V_m,V_n]=(n-m)V_{m+n}$ whenever $m+n\ge-1$.
For the conformal module write $E_k=\End_{\Vir}F_k$ and
$\coef{a}=[\la^a]L_\la$.
\begin{theorem}\label{thm:jets}
The restricted graded dual $F_k^\circ$ identifies with $\Q/I^{k+1}$
under coefficientwise transposition of the action. More precisely,
\begin{equation}\label{eq:antidual}
 E_k^{\op}\simeq\End_{\Wit}(\Q/I^{k+1}),\qquad
 \End_{\Vir}(\Z)^{\op}\simeq\End_{\Wit}(\Q).
\end{equation}
Inclusions of truncations transpose to the natural quotient maps.
\end{theorem}
\begin{proof}
Pair monomials by $\langle z^\alpha,x^\eta\rangle=\alpha!\delta_{\alpha,\eta}$.
Then $z_i^*=\pp_{x_i}$ and $\pp_{z_i}^*=x_i$. The basis
$z_1,\ldots,z_{r-1},X$ is dual to
$x_1-x_r,\ldots,x_{r-1}-x_r,x_r$. Thus
$\ann_\Q(F_k)=I^{k+1}$ in the perfect degreewise pairing.
Expanding \eqref{eq:polynomial} gives
\begin{equation}\label{eq:expand}
 L_\la=X+\la(D+E)+
 \sum_{m\ge1}\frac{\la^{m+1}}{(m+1)!}\Del_m,\qquad
 \Del_m=\sum_i\big(z_i\pp_{z_i}^{m+1}+(m+1)d_i\pp_{z_i}^m\big),
\end{equation}
where $E=\sum_i z_i\pp_{z_i}$. Set $\Del_{-1}=X$ and
$\Del_0=D+E$. Then $\Del_m^*=V_m$ for $m\ge-1$.
Commutation with $\Del_0$ or $V_0$ forces every endomorphism to
preserve degree. Since the homogeneous components are finite-dimensional,
transposition is invertible in each degree and reverses composition.
This proves \eqref{eq:antidual} with the original density weights.
\end{proof}

\begin{lemma}\label{lem:window}
An element of $E_k^{\op}$ is uniquely specified by endomorphisms
of $\Q_0,\ldots,\Q_k$ commuting with each $V_m$ whenever the source
and target degrees both lie in $[0,k]$. Every such family occurs.
We call $[0,k]$ the degree window.
\end{lemma}
\begin{proof}
The quotient by $I^{k+1}$ leaves all degrees through $k$ unchanged.
Transposing a family in this range gives maps commuting with $X$
wherever both degrees lie in the window. The basis in \eqref{eq:rank}
therefore gives a unique $\C[X]$-linear extension to $F_k$.
For $m\ge1$ each $\Del_m$ lowers degree, so the extension intertwines
\eqref{eq:expand} on all free generators. Sesquilinearity gives the
identity on $F_k$. Restriction to the window recovers the original
family after transposition.
\end{proof}

Thus conformal endomorphisms preserve $F_j=\C[X]\Z_{\le j}$, since
they commute with $X$ and $D+E$. The same test describes maps
$J_k(\bd)\to J_k(\beq)$ for equal total weights, even for different
lengths. Extend the transposed maps from the target's dual to the
source's dual, with all translation shifts zero.

\section{Singular vectors and invariant differential operators}\label{sec:sing}
Let $L=\Wit_+=t^2\C[t]\pp_t$. We call a homogeneous polynomial
\emph{singular} if it transforms as the generator of a rank-one
conformal module. By \eqref{eq:expand}, the singular polynomials
of degree $j$ form the space
\begin{align}
 \cS_j(\bd)&=\{u\in\Z_j:L_\la u=(X+(D+j)\la)u\}\notag\\
 &=\Z_j\cap\ker\Del_1\cap\ker\Del_2
   \simeq H_0(L,\Q_{\bd})_j^* .\label{eq:sing}
\end{align}
Indeed $[\Del_m,\Del_n]=(m-n)\Del_{m+n}$ by transposition,
so $\Del_1$ and $\Del_2$ generate all the $\Del_m$ with $m\ge1$.
Here $H_0(L,\Q_{\bd})=\Q/L\Q$ is a quotient of graded vector
spaces, since the span $L\Q$ need not be an ideal.

\subsection{The length of the symbol algebra}
\begin{theorem}\label{thm:length}
For every $\bd\in\C^r$ one has $\sum_{j\ge0}\dim\cS_j(\bd)\le(r+1)!$.
\end{theorem}
\begin{proof}
Fix a point $z^0$ with positive real coordinates. At this point
the principal symbols of $\Del_1,\ldots,\Del_r$ are
$p_m(\xi)=\sum_i z_i^0\xi_i^{m+1}$. If $\xi$ is a common zero,
list its distinct nonzero coordinate values as $u_1,\ldots,u_s$ and
put $b_l=\sum_{\xi_i=u_l}z_i^0$. Then $\sum_l b_l u_l^{m+1}=0$
for $1\le m\le s$. The matrix is a Vandermonde matrix times an invertible
diagonal matrix. Thus all $b_l$ vanish, which forces $s=0$.
The $r$ symbols form a homogeneous system of parameters in a polynomial
ring in $r$ variables, hence a regular sequence. The Hilbert series of
the quotient by their ideal $J$ is
\[
 \sum_{h\ge0}\dim(\C[\xi]/J)_h\,t^h
 =\prod_{m=1}^r(1+t+\cdots+t^m).
\]
Here we use the Cohen--Macaulay property of polynomial rings
and the Hilbert series exact sequence for a homogeneous nonzerodivisor
\cite{Eis}.

Filter the common polynomial solutions of $\Del_m u=0$ $(m\ge1)$
by their order of vanishing at $z^0$. Let $U^h$ denote the solutions
vanishing to order at least $h$. For $u\in U^h$, the degree-$h$
Taylor term annihilates $J_h$ under the differential pairing.
Indeed, applying $\pp^\nu$ to $\Del_m u$ at $z^0$ for
$|\nu|=h-m-1$ kills every contribution of lower order and gives the
pairing with $\xi^\nu p_m$. The map
$U^h/U^{h+1}\to(\C[\xi]/J)_h^*$ is therefore injective.
The filtration stabilizes above the top degree of the quotient,
and its intersection is zero by Taylor's formula. Since each operator
is homogeneous, the solution space is the direct sum of its homogeneous
parts. Summing the inequalities and evaluating the Hilbert series at
$t=1$ gives the bound.
\end{proof}

\subsection{Degree bounds by restriction to hyperplanes}
The preceding argument bounds the order of vanishing at $z^0$.
To bound the degree of a singular polynomial, we work with the
coinvariants of $L$. We allow twists so that the class
of actions is closed under the hyperplane
restrictions of \cite[Lemma 1.16]{FKK}. In $s$ variables write
$Q^{(s)}=\C[x_1,\ldots,x_s]$ and take
\[
 g=\prod_i x_i^{b_i}\prod_{i<j}(x_i-x_j)^{b_{ij}},
 \qquad b_i,b_{ij}\in\mathbb N .
\]
For $f\in t^2\C[t]$, put
\begin{equation}\label{eq:twist}
 U_f h=g^{-1}\sum_i\big(f(x_i)\pp_i+d_i f'(x_i)\big)(gh).
\end{equation}
Here $\pp_i$ means $\pp/\pp x_i$. The extra scalar term is polynomial,
\[
 \sum_i b_i\frac{f(x_i)}{x_i}+
 \sum_{i<j} b_{ij}\frac{f(x_i)-f(x_j)}{x_i-x_j}.
\]
Write $C_s=Q^{(s)}/\sum_f U_f Q^{(s)}$ for the coinvariants,
suppressing $g$ and $\bd$ from the notation. The action by $t^{m+1}$ raises degree by $m$.

\begin{lemma}\label{lem:ideal}
For $s\ge1$ the span $\sum_f U_f Q^{(s)}$ contains a principal ideal
$(B)$ generated by a product of at most $2s$ forms $x_i$ or $x_i-x_k$,
counted with multiplicity. If $d_i\ne1$, we may take
\[
 B=B_i=x_i^2\prod_{k\ne i}(x_i-x_k)^{m_k},
 \qquad m_k\in\{1,2\},\qquad m_k=2\ \text{if }d_k\ne1 .
\]
If all weights are one, we may take $B=\prod_i x_i$.
\end{lemma}
\begin{proof}
For $F(t,x)=\sum_{m\ge1}t^{m+1}h_m(x)$ the chain rule gives
\begin{equation}\label{eq:div}
 \sum_{m\ge1}U_{t^{m+1}}h_m
 =g^{-1}\sum_i\pp_i\big(g F(x_i,x)\big)
       +\sum_i(d_i-1)F_t(x_i,x).
\end{equation}
The first sum on the right is differentiated after substitution.
If $d_i\ne1$, take $F=t^2(t-x_i)\prod_{k\ne i}(t-x_k)^{m_k}h(x)$.
All substituted values vanish. At $x_k$ with $k\ne i$ either the root
is double or $d_k-1=0$, so \eqref{eq:div} gives $(d_i-1)B_i h$
for arbitrary $h$.

If all $d_i=1$, put $P(t)=\prod_i(t-x_i)$ and
$F=t(P(0)-P(t))h(x)$, which is divisible by $t^2$. Then
$F(x_i,x)=x_iP(0)h(x)$. For homogeneous $h$, Euler's identity
reduces \eqref{eq:div} to $(2s+\deg g+\deg h)P(0)h$.
The scalar is nonzero, proving the claim.
\end{proof}

\begin{lemma}\label{lem:hyper}
Let $B=l_1\cdots l_b$ be a product of coordinate forms or their
pairwise differences. The module $Q^{(s)}/(B)$ has a filtration
with layers of the form \eqref{eq:twist} in $s-1$ variables, shifted
by $0,\ldots,b-1$. If the coinvariants of all such modules vanish
above degree $N$, those of the quotient vanish above degree $N+b-1$.
In degree $N+b-1$ the last layer maps onto the coinvariants of
the quotient.
\end{lemma}
\begin{proof}
Put $g_a=l_1\cdots l_a$, $g_0=1$. Each ideal $(g_a)$ is invariant
since each form divides its derivative under $\sum_i f(x_i)\pp_i$.
Multiplication by $g_a$ identifies $(g_a)/(g_{a+1})$ with
$Q^{(s)}/(l_{a+1})$ shifted up by $a$, with the action for the
twist $gg_a$ restricted to $l_{a+1}=0$.

Indeed, write $b'_i,b'_{ik}$ for the exponents of $gg_a$, using
symmetric indices for pairs. Restrict the polynomial action after
division, even if $gg_a$ vanishes on the hyperplane. On $x_i=0$
we have $f(0)=f'(0)=0$ and $(f(t)/t)|_{t=0}=0$. The divided
difference for $i,k$ becomes $f(x_k)/x_k$, adding $b'_{ik}$ to
the exponent at $x_k$. On $x_i=x_k$ it becomes $f'$, so the merged
weight is $d_i+d_k+b'_{ik}$ and the other incident exponents add.
Thus a uniform degree bound $N$ for coinvariants in $s-1$ variables
gives the bound $N+b-1$ for those of $Q^{(s)}/(B)$ by right
exactness. In degree $N+b-1$ the last layer $(g_{b-1})/(B)$
surjects on coinvariants since every earlier layer contributes zero.
\end{proof}

\begin{theorem}\label{thm:degree}
Put $\beta_0=0$ and $\beta_s=s^2-s+1$ for $s\ge1$.
For all weights and twists in \eqref{eq:twist},
\[
 H_0(L,Q^{(s)})_j=(C_s)_j=0\qquad(j>\beta_s).
\]
If some $d_i=1$, vanishing holds also at $j=\beta_s$.
The same bounds hold for $\cS_j(\bd)$ with $s=r$.
\end{theorem}
\begin{proof}
Since $(B)$ lies in the span of the images of the $U_f$ by
Lemma~\ref{lem:ideal}, passing to $Q^{(s)}/(B)$ leaves the
coinvariants unchanged. We prove the two bounds together by
induction on $s$. For $s=0$ we have
$Q^{(0)}=\C$, and for $s=1$ the ideals $(x_1^2)$ and, at weight
one, $(x_1)$ suffice. Let $s\ge2$ and $u=\#\{k:d_k=1\}$.
If $u=s$, the product $\prod_i x_i$ gives the bound
$\beta_{s-1}+s-1\le\beta_s-1$. Otherwise choose any $i$ with
$d_i\ne1$ and use $B_i$ with $m_k=1$ exactly when $d_k=1$.
Since $b=\deg B_i=2s-u$, the bound is
\[
 J=\beta_{s-1}+b-1=\beta_s+1-u .
\]
This suffices for $u\ge2$. For $u=0,1$ suppose there is a nonzero
functional $\la$ on $(C_s)_J$, viewed on $Q^{(s)}$ by pullback
and extended by zero in other degrees.

For any $k\ne i$ put $x_i-x_k$ last in the filtration of $B_i$.
By Lemma~\ref{lem:hyper},
\[
 \phi_{ik}(h)=\la\!\left(\frac{B_i}{x_i-x_k}h\right)
\]
is a nonzero functional on the degree $\beta_{s-1}$ coinvariants
of the hyperplane $x_i=x_k$. Its merged weight is
$d_i+d_k+b_{ik}+m_k-1$, since the preceding factors add $m_k-1$
to the pair exponent.

Now take $F=t^2\prod_{k\ne i}(t-x_k)^{m_k}h(x)$ in \eqref{eq:div}.
Only $F(x_i,x)=B_i h$ contributes to the first sum on the right,
and only $F_t(x_i,x)=(\pp_i B_i)h$ can contribute to the second.
Expanding and using $\la(B_i\pp_i h)=0$ gives
\[
 (2d_i+b_i)\la\!\left(\frac{B_i}{x_i}h\right)
 +\sum_{k\ne i}(m_kd_i+b_{ik})\phi_{ik}(h)=0 .
\]
Fix $j\ne i$, choosing $d_j=1$ if $u=1$. Replace $h$ by $Rh$ with
$R=x_i\prod_{k\ne i,j}(x_i-x_k)$. All terms except the $j$th
now involve multiples of $B_i$, so
$(m_jd_i+b_{ij})\phi_{ij}(Rh)=0$ for all $h$.
If the coefficient were nonzero, $\phi_{ij}$ would descend to a
nonzero functional on the coinvariants of the merged ring modulo
$(R)$. On $x_i=x_j$ the product $R$ still has $s-1$ linear factors,
so the filtration and induction bound these coinvariants by
$\beta_{s-2}+s-2<\beta_{s-1}$, a contradiction.

Thus $m_jd_i+b_{ij}=0$. If $u=1$, the merged weight is
$d_i+1+b_{ij}=1$. If $u=0$, interchanging $i,j$ in the argument
gives $2d_i=2d_j=-b_{ij}$, so the merged weight is again
$d_i+d_j+b_{ij}+1=1$. In either case the stronger induction
hypothesis forces $\phi_{ij}=0$, a contradiction. Taking $g=1$
and using \eqref{eq:sing} proves the singular degree bounds.
\end{proof}

\begin{corollary}\label{cor:general}
For fixed $r$ and general common weight $\D$, the highest singular
degree is exactly $\cb$.
\end{corollary}
\begin{proof}
After division by $\D$ the first $r$ equations specialize at
$\D^{-1}=0$ to the classical harmonic equations
$\sum_i\pp_{z_i}^m u=0$, $1\le m\le r$. Their common kernel is dual
to the quotient by the first $r$ power sums, of top degree $\cb$.
In each degree $\cb<j\le\beta_r$ a maximal minor is nonzero at
this specialization, hence nonzero away from finitely many weights.
Theorem~\ref{thm:degree} excludes higher degrees. The Vandermonde
determinant is singular for every common weight, since the operators
$\Del_m$ for $m\ge1$ lower degree and no smaller degree contains the
sign representation.
\end{proof}

\subsection{Invariant differential operators}
Consider maps from a tensor product to a single density module,
as in \cite[Section 6.1]{DMS}. For polynomial densities, equivariance
alone forces such a map to be a differential operator of finite order.

\begin{corollary}\label{cor:operators}
The space $\Hom_{\Wit}(\Q_{\bd},\Dens_\mu)$ vanishes unless
$j=\mu-D\in\{0,\ldots,\beta_r\}$. In that range it is isomorphic
to $\cS_j(\bd)$ by the correspondence
\[
 u=\sum_{|\alpha|=j}u_\alpha z^\alpha
 \longmapsto
 T_u(g_1\ot\cdots\ot g_r)(t)=
 \sum_{|\alpha|=j}u_\alpha\prod_{i=1}^r g_i^{(\alpha_i)}(t).
\]
The sum of the dimensions over all $\mu$ is at most $(r+1)!$.
For a general common input weight the largest order is $\cb$.
\end{corollary}
\begin{proof}
Given an intertwiner $T$, let $\eta(q)=(Tq)(0)$. Equivariance
under translation and dilation gives
\[
 (Tq)(t)=\sum_{n\ge0}\frac{t^n}{n!}\eta(V_{-1}^n q)
   =\eta\big(q(x_1+t,\ldots,x_r+t)\big),\qquad
 \eta V_0=\mu\eta.
\]
Thus $\eta$ is supported in degree $j=\mu-D$. Since every positive
mode on $\Dens_\mu$ takes values in polynomials vanishing at the origin, $\eta$ kills $L\Q_{\bd}$. By \eqref{eq:sing} it is paired with
a unique $u\in\cS_j(\bd)$ if $j\in\mathbb N$, and vanishes otherwise.
Evaluating on a pure tensor gives the displayed formula for $T_u$.

Conversely, the coefficient of $f^{(m+1)}$ in
$(fg_i'+d_i f'g_i)^{(\alpha_i)}$ for $1\le m\le\alpha_i$ is
\[
 \left(\binom{\alpha_i}{m+1}+d_i\binom{\alpha_i}{m}\right)
                 g_i^{(\alpha_i-m)} .
\]
For $\mu=D+j$ the terms in $f$ and $f'$ cancel between the source
and target actions. The difference is
$\sum_{m\ge1} f^{(m+1)} T_{\Del_m u}/(m+1)!$, zero for singular $u$.
The bounds now follow from Theorems~\ref{thm:length}
and~\ref{thm:degree} and Corollary~\ref{cor:general}.
\end{proof}

\begin{example}\label{ex:zeroone}
If $u$ entries are zero and $v=r-u$ are one, there is an exact formula
\[
 \sum_j\dim\cS_j(\bd)t^j
   =\sum_{a=0}^u\binom ua t^a [v+a]_t!,
 \qquad [n]_t!=\prod_{i=1}^n(1+t+\cdots+t^{i-1}).
\]
Indeed $\Dens_0=\C\oplus x\C[x]$ as an $L$-module, and differentiation
identifies the second summand with $\Dens_1$, lowering degree by one.
For $n$ variables the coinvariants of $(x\C[x])^{\ot n}$ have series
$t^n[n]_t!$ by the full-support monomial basis in
\cite[Corollary 23]{Dot}, extended to $\C$. Differentiating in all
slots gives $[n]_t!$ when all $n$ weights are one. Choosing the
second summand in $a$ of the $u$ zero-weight slots gives the displayed
formula, with $[0]_t!=1$.
Its top degree is $\cb+u$. At $v=0$ this recovers
\cite[Corollary 24]{Dot}. In particular the all-zero dimension is
$r!\sum_{a=0}^r1/a!$, compared with the uniform bound $(r+1)!$.
\end{example}

\subsection{The first deviation from classical harmonics}
Let $R_0=\Q^{S_r}$ and $\coinv_r=\Q/(R_{0,+}\Q)$, where the plus
sign denotes the positive-degree ideal of $R_0$. For a partition
$\gamma$ of $r$ put $b(\gamma)=\sum_i(i-1)\gamma_i$ and write
$\gamma'$ for its transpose. The graded multiplicity of the Specht module $S^\gamma$
in $\coinv_r$ is the fake degree
\begin{equation}\label{eq:fake}
 f_\gamma(t)=t^{b(\gamma)}
 \frac{\prod_{i=1}^r(1-t^i)}{\prod_{u\in\gamma}(1-t^{h(u)})},
 \qquad \deg f_\gamma=\cb-b(\gamma'),
\end{equation}
where $h(u)$ is the hook length~\cite[Ch.~7]{Sta}. Take
the image $\mathcal U$ of a graded $S_r$-equivariant section of the quotient.
Multiplication
$R_0\ot\mathcal U\to\Q$ is an isomorphism by graded Nakayama and comparison
of Hilbert series, using the invariant-ring basis of Lemma~\ref{lem:artin}.

\begin{theorem}\label{thm:harmonic}
For a general common weight, write $\cS_j=\cS_j(\D,\ldots,\D)$.
Then
\[
 [\cS_j:S^\gamma]\le [t^j]f_\gamma(t),
 \qquad\text{with equality for }j\le b(\gamma)+r .
\]
For $r\le5$ the graded module is isomorphic to $\coinv_r$.
For $r=6$ its graded character is that of $\coinv_6$ with one
$S^{(3,2,1)}$ removed in degree $11$. In particular
\[
 \sum_j\dim\cS_j\,t^j=[6]_t!-16t^{11},\qquad
 [n]_t!=\prod_{i=1}^n(1+t+\cdots+t^{i-1}).
\]
\end{theorem}
\begin{proof}
To each vector in a homogeneous basis of $\mathcal U$ apply all
ordered words in
$A_m=\D^{-1}V_m/(m+1)$, $1\le m\le r$, including the empty word.
As $\D^{-1}\to0$ these become the monomials in the free generators
$p_m=\sum_i x_i^m$ of $R_0$, times the chosen basis. Thus the words
are a basis through degree $\beta_r$ away from finitely many weights.
All maps respect $S_r$. The nonempty words are in $L\Q$, giving
the upper bound by \eqref{eq:sing} and self-duality of the Specht
modules. Higher degrees vanish by Theorem~\ref{thm:degree}.

Type $\gamma$ first occurs in degree $b(\gamma)$. For
$j\le b(\gamma)+r$, expand each term of $(L\Q)_j$ of this type
using the word basis on its input. The sum of the indices in each
resulting word is at most $r$. Ordering by the Witt brackets produces
only nonempty words with indices at most $r$. Hence the classes of
the empty words stay independent in this range.

The maximum of $\cb-b(\gamma)-b(\gamma')$ for $r=1,\ldots,5$
is respectively $0,0,1,2,4$. For six factors this difference exceeds six only for
$\gamma=(3,2,1)$.
Indeed $b(\gamma)+b(\gamma')=\sum_{(i,j)\in\gamma}(i+j-2)$ is minimized
by filling successive antidiagonals, uniquely so at size six.
Here $b=4$, the width is seven and the leading coefficient of
$f_\gamma$ is one. Thus the sole possible loss is at degree eleven.

To decide whether this copy survives, it suffices to compute one
minor. Fill the rows of $(3,2,1)$ with $1,2,3$, then $4,5$, then $6$. Let $e$ be the column antisymmetrizer
times the row symmetrizer, without normalization. It selects a line
in each copy of this type and annihilates the others~\cite{James}.
By \eqref{eq:fake}, $\dim e\Q_{11}=81$, the coefficient of $t^{11}$
in $t^4/((1-t)^3(1-t^3)^2(1-t^5))$.

Let $B_i$ be the lexicographically ordered nonnegative exponent
tuples of sum $i$ increasing weakly along rows and strictly down
columns. At $\D=2$ take the coefficient rows $x^\nu$, $\nu\in B_{11}$,
of the $81$ columns
\[
 V_1 e x^\alpha\quad(\alpha\in B_{10}),\qquad
 V_2 e x^\alpha\quad(\alpha\text{ among the first }27\text{ of }B_9).
\]
Here $|B_{10}|=54$. The absolute determinant is
\[
 2^{193}3^{42}5^4 7^2 11^3\cdot13\cdot23\cdot151\cdot7057 .
\]
In the column for $V_m e x^\alpha$, each term $c x^\eta$ of $e x^\alpha$
contributes
$c(\eta_i+2(m+1))$ to row $\eta+m e_i$ whenever that row is present.
The supplementary program \texttt{SixFactors.py} evaluates the
determinant by fraction-free elimination. Thus $e(L\Q)_{11}=e\Q_{11}$
at this weight and generically. The lost Specht module has dimension
$6!/(5\cdot3^2)=16$.
\end{proof}

\section{Homological bounds and uniform stabilization}\label{sec:tower}
\subsection{The kernel of restriction}
By Theorem~\ref{thm:jets}, $E_k^{\op}\simeq\mathscr E_k(\bd)$,
with restriction on $F_k$ corresponding to descent on $J_k(\bd)$.
We compute the kernel on the conformal side.

\begin{proposition}\label{prop:tower}
For $r\ge2$, with $\Res_k:E_k\to E_{k-1}$ denoting restriction, one has
\begin{align}
 \End_{\Vir}(\Z)&\simeq\varprojlim_k E_k,\label{eq:limit}\\
 \ker\Res_k&\simeq
  \Hom_\C\big(\Sym^k(P/\C e),\cS_k(\bd)\big),\qquad k\ge1.\label{eq:kernel}
\end{align}
The second identification is of vector spaces. Thus, for
$h_j=\binom{j+r-2}{r-2}$, the dimension of the kernel is
$h_k\dim\cS_k(\bd)$.
\end{proposition}
\begin{proof}
Since $\Z$ is the union of the $F_k$, a compatible family defines
a unique endomorphism of $\Z$. Conversely, every endomorphism
preserves the filtration because it commutes with multiplication
by $X$ and the Euler operator.
An endomorphism vanishing on $F_{k-1}$ factors uniquely through
$F_k/F_{k-1}$. By \eqref{eq:graded} the images of its generating space
must transform with weight $D+k$. Comparing $\coef{1}$ places them
in ordinary degree $k$, where the remaining conditions are
\eqref{eq:sing}. Every such assignment extends by $\C[X]$-linearity.
\end{proof}

In particular $\Res_j$ is injective for $j>\beta_r$, and $E_0=\C$ gives
\begin{equation}\label{eq:finitedim}
 \dim E_k\le \sum_{j=0}^k h_j\dim\cS_j(\bd)\le h_{\beta_r}(r+1)! .
\end{equation}
For $r=1$ the centralizer is scalar at every order, directly by
$V_0,V_{-1}$. In \eqref{eq:finitedim} and in the relative multiplicity
formulas we take $r\ge2$.

\subsection{A uniform bound on relations}\label{sec:relations}
In a one-chain we write $t^a$ for $t^a\pp_t$. Thus the chain
degree of $t^a x^\nu$ is $a+|\nu|-1$. Multiplication by a homogeneous
factor of ordinary degree $h$ that takes polynomials to one-chains
therefore shifts degree by $h-1$.

\begin{theorem}\label{thm:relations}
Put $\bnd_s=(s+1)(s+2)$ for $s\ge0$.
Give $Q^{(s)}$ any of the twisted actions \eqref{eq:twist}
and $t^{m+1}\pp_t\in L$ degree $m$. Then
\[
 H_1(L,Q^{(s)})_j=0\qquad(j>\bnd_s).
\]
\end{theorem}
\begin{proof}
We argue by induction on $s$. For $s=0$ the abelianization
$H_1(L,\C)=L/[L,L]$ is concentrated in degrees one and two.
Suppose $s\ge1$.
Identify one-chains $L\ot Q^{(s)}$ with $t^2 Q^{(s)}[t]$ by omitting
$\pp_t$. For a one-chain $F(t,x)$ put
\[
 X_F=\sum_i F(x_i,x)\pp_i,\qquad
 dF=g^{-1}\sum_i\pp_i\big(gF(x_i,x)\big)
       +\sum_i(d_i-1)F_t(x_i,x).
\]
By \eqref{eq:div}, $d$ is the chain differential. In particular
$d(aF)=a\,dF+X_F(a)$ for $a\in Q^{(s)}$. Set
\[
 \{F,G\}=FG_t-GF_t+X_F(G)-X_G(F),
\]
where $X_F$ acts on the coefficients in $Q^{(s)}$. The chain rule gives
\[
 X_F\big(G(x_i,x)\big)=(X_FG)(x_i,x)+F(x_i,x)G_t(x_i,x).
\]
Subtracting the identity with $F,G$ interchanged gives
$X_{\{F,G\}}=[X_F,X_G]$. The expression
\begin{equation}\label{eq:chainboundary}
 (dF)G-(dG)F+\{F,G\}
\end{equation}
is a boundary. Indeed, for $F=fa$, $G=pb$ with $f,p\in L$ and
$a,b\in Q^{(s)}$, it equals
$p\ot U_f(ab)-f\ot U_p(ab)+[f,p]\ot ab$,
the boundary of $(f\wedge p)\ot ab$ in our sign convention.
Its differential is $(U_pU_f-U_fU_p+U_{[f,p]})(ab)=0$.
Bilinearity gives the general case.

Let $P(t)=\prod_i(t-x_i)$, and take $e=1$ if all $d_i=1$ and
$e=2$ otherwise. Every element of
$T=t^2P(t)^eQ^{(s)}[t]$ is a cycle by \eqref{eq:div}.
For $f\in L$, $H\in T$, the
boundary \eqref{eq:chainboundary} becomes
\[
  (df)H+\{f,H\}
   =\big(U_f+f(t)\pp_t-f'(t)\big)H,
\]
where $U_f$ acts on the $x$-coefficients. Factoring out $t^2P(t)^e$
identifies this action on $T$ with \eqref{eq:twist} in $s+1$ variables,
of weights $(d_1,\ldots,d_s,-1)$ and twist $g t^2P(t)^e$.
Since chain degree is ordinary degree minus one, the shift is $es+1$.
By Theorem~\ref{thm:degree} every element of $T$ in chain degree
$j>\bnd_s$ is a sum of these boundaries because
\[
 \beta_{s+1}+es+1=s^2+(e+1)s+2\le(s+1)(s+2)=\bnd_s .
\]

We claim that every cycle $BG$ of degree $j>\bnd_s$ is a boundary,
where $B$ is chosen as in Lemma~\ref{lem:ideal}.
First suppose $d_a\ne1$. Take
\[
 F=t^2(t-x_a)\prod_{i\ne a}(t-x_i)^2,\qquad
 B=x_a^2\prod_{i\ne a}(x_a-x_i)^2.
\]
Then $X_F=0$ and $dF=(d_a-1)B$. The derivation
$G\pp_t+X_G$ preserves each of the ideals $(t)$ and $(t-x_i)$,
since $G(t,x)-G(x_i,x)$ is divisible by $t-x_i$.
Hence $F$ divides $(G\pp_t+X_G)F$, and
$\{F,G\}-(dG)F=FH$ for some $H\in Q^{(s)}[t]$.
By \eqref{eq:chainboundary}, $(d_a-1)BG+FH$ is a boundary.
As $d(BG)=0$, we get
\[
 0=d(FH)=(d_a-1)B H(x_a,x).
\]
Hence $t-x_a$ divides $H$, so $FH\in T$. Its degree is $j$,
which proves the claim in this case.

Suppose now that all $d_i=1$. Set $B=P(0)$ and $F=t(B-P(t))$.
Writing $E_x=\sum_i x_i\pp_i$, we have
$X_F=B E_x$ and $dF=(2s+\deg g)B$. Since $G$ has chain degree
$j-s$ and $B\,dG+X_G(B)=0$, we obtain
\[
 [X_F,X_G]=(j-s)B X_G-X_G(B)E_x
           =(j-s)B X_G+(dG)X_F .
\]
Thus $\{F,G\}-(dG)F-(j-s)BG$ vanishes at each $t=x_i$
and lies in $T=t^2P(t)Q^{(s)}[t]$. Modulo $T$, the boundary
\eqref{eq:chainboundary} equals $(j+s+\deg g)BG$.
The scalar is nonzero, proving the claim.

The one-chains with coefficients in $BQ^{(s)}$ are exactly the
multiples of $B$ in $t^2Q^{(s)}[t]$. Thus for $j>\bnd_s$ the first
arrow in the exact sequence
\[
 H_1(L,BQ^{(s)})_j\longrightarrow H_1(L,Q^{(s)})_j
 \longrightarrow H_1(L,Q^{(s)}/(B))_j
\]
is zero. Filter the quotient by Lemma~\ref{lem:hyper}.
Each subquotient has $s-1$ variables and a shift at most $2s-1$.
Since $\bnd_{s-1}+2s-1=\bnd_s-3$, the induction hypothesis and
the long exact sequences of the filtration show that the rightmost
group vanishes. Exactness now gives the assertion.
\end{proof}

\subsection{Extension one degree at a time}
For a second tuple $\beq$ of length $s$ write $D'=\sum_i e_i$.
Use $V'_m$ for its operators and $\ell_0=D-D'$.
We take all negative-degree components to be zero. Thus a map to
degree $j+\ell_0<0$ vanishes, and for $j+\ell_0=0$ translation
annihilates its image. For $s=1$ all target jets are the full module
since $I_1=0$. A negative lower bound on jet order imposes no
condition beyond nonnegativity.

\begin{lemma}\label{lem:extend}
Suppose $\ell_0\in\mathbb Z$. A family of maps
$C_j:\Q_{\bd,j}\to\Q_{\beq,j+\ell_0}$ for $0\le j\le n$,
$n\ge\bnd_r$, satisfying
\begin{equation}\label{eq:interwindow}
    C_{j+m}V_m=V'_m C_j\qquad(m\ge-1,\ 0\le j\le n,\ j+m\le n)
\end{equation}
with $C_{-1}=0$, extends uniquely to a $\Wit$-map
$\Q_{\bd}\to\Q_{\beq}$.
\end{lemma}
\begin{proof}
Let $j=n+1$. By Theorem~\ref{thm:degree}, every element of degree
$j$ is a sum of images of positive modes. We must therefore set
\begin{equation}\label{eq:newcomponent}
 C_j\left(\sum_{m=1}^j V_m q_{j-m}\right)
     =\sum_{m=1}^j V'_m C_{j-m}q_{j-m}.
\end{equation}
To see that it is well defined, view a relation on the left as a
cycle of degree $j$ in $L\ot\Q_{\bd}$. By Theorem~\ref{thm:relations}
it is a sum of boundaries. Write $l_m=t^{m+1}\pp_t$.
A boundary for $l_a\wedge l_b\ot q$, $a,b\ge1$, is
\[
 l_b\ot V_a q-l_a\ot V_b q+(b-a)l_{a+b}\ot q.
\]
The right side of \eqref{eq:newcomponent} sends it to
$(V'_b V'_a-V'_a V'_b+(b-a)V'_{a+b})C_{j-a-b}q=0$.
The intermediate source degrees are strictly below $j$.

The Euler eigenvalues agree since $D'+j+\ell_0=D+j$.
For the lowering operator, use
$V_{-1}V_m q=V_m V_{-1}q+(m+1)V_{m-1}q$ on each summand.
Applying $C_{j-1}$ and the previous equations yields
$V'_{-1}V'_m C_{j-m}q$, also when $m=1$ or $q$ is constant.
Thus all equations hold through degree $j$. Induction proves existence,
and \eqref{eq:newcomponent} gives uniqueness.
\end{proof}

\begin{theorem}\label{thm:stab}
Let $a,b\ge0$. If $\ell_0\notin\mathbb Z$, the full and jet Hom
spaces vanish. If $\ell_0\in\mathbb Z$ and $b\ge\bnd_r+\ell_0$,
passage to quotients gives a bijection
\begin{equation}\label{eq:mixedjets}
 \{C\in\Hom_{\Wit}(\Q_{\bd},\Q_{\beq})\mid
 C(I_r^{a+1})\subseteq I_s^{b+1}\}
 \xrightarrow{\ \sim\ }
 \Hom_{\Wit}(J_a(\bd),J_b(\beq)).
\end{equation}
If $b\le a+\ell_0$, every full intertwiner satisfies the ideal
condition. In particular, taking $\beq=\bd$ and $a=b\ge\bnd_r$
proves the stabilization in Theorem~\ref{main:A}.
\end{theorem}
\begin{proof}
The Euler spectra force the shift $\ell_0$ and give vanishing
for nonintegral shifts. Formula~\eqref{eq:descent} shows that a full
intertwiner sends $I_r^h$ into $I_s^{h+\ell_0}$ whenever
$h+\ell_0\ge0$, proving the assertion on ideals.

Write $\pi_{\bd},\pi_{\beq}$ for the two quotient maps.
Given $u:J_a(\bd)\to J_b(\beq)$, first form
$u\pi_{\bd}:\Q_{\bd}\to J_b(\beq)$. For $0\le j\le\bnd_r$ the
target degree $j+\ell_0$ is at most $b$, so this component lifts
uniquely to the polynomial ring. These lifts satisfy
\eqref{eq:interwindow} through degree $\bnd_r$, including the
equation $V'_{-1}u\pi_{\bd}(1)=0$. Even if $a<\beta_r$, precomposition with
$\pi_{\bd}$ supplies all the required source degrees. Lemma~\ref{lem:extend} gives a full intertwiner $C$.
The maps $\pi_{\beq}C$ and $u\pi_{\bd}$ agree through degree
$\bnd_r$ and hence everywhere, since the source is generated in
degrees at most $\beta_r$. This gives the ideal condition and
surjectivity. A full intertwiner inducing zero vanishes on the same
generating degrees, proving injectivity.
\end{proof}

\begin{corollary}\label{cor:family}
For fixed $r$ the loci $\{\bd:\dim\mathscr E_\infty(\bd)\ge a\}$
are determinantal closed subsets of $\C^r$. There is a finite
stratification into locally closed sets on which the stable
centralizers form algebraic vector bundles of associative algebras.
\end{corollary}
\begin{proof}
Take $k=\bnd_r$ in Lemma~\ref{lem:window} and
Theorem~\ref{thm:stab}. The defining matrix has polynomial entries.
Its rank conditions give the stated closed sets. On each constant-rank
stratum the kernel is a subbundle of the trivial bundle of graded
matrices, and componentwise matrix composition restricts to regular
multiplication. This proves the remaining assertions of
Theorem~\ref{main:A}.
\end{proof}

The same argument applies to $\dim E_k$ for fixed $k$. The shifts
$a_i$ add only a scalar to $T$. Proposition~\ref{thm:first} gives
nonisomorphic algebras of the same dimension.

Given endomorphisms $u$ of $F_{k-1}$ and $v$ of the top layer,
the obstruction to lifting them to $F_k$ is $u_*\xi-v^*\xi$ in
$\Ext^1_{\Vir}(F_k/F_{k-1},F_{k-1})$, where $\xi$ is the extension
class of $F_k$. A lift identifies the pushout along $u$ with the
pullback along $v$ by the identity on the ends. Conversely such an
identification, composed with the canonical maps into the pushout
and out of the pullback, gives a lift.

\section{Discriminant operators and rigidity}\label{sec:stable}
Set $R_0=\Q^{S_r}$ and $\delta=\prod_{i<j}(x_i-x_j)$.
Write $M_h$ for multiplication by $h$ and $\rho_{\bd}$ for the action of $U(\Wit)$ on $\Q_{\bd}$.
We construct a single element of the enveloping algebra and compare
its actions on products of different lengths.

\subsection{Multiplication in the enveloping algebra image}
For $N$ auxiliary variables define the linear map
\[
 \Psi_N:\C[t_1,\ldots,t_N]\longrightarrow U(\Wit),\qquad
 \prod_{a=1}^N f_a(t_a)\longmapsto
 (f_1\pp_t)\cdots(f_N\pp_t).
\]
The map $\Psi_N$ multiplies the factors in the indicated order.
It need not be an algebra homomorphism.
For $N=2r$ set $H_r(t)=\prod_{a<b}(t_a-t_b)^2$.
Given $b\in R_0$, choose a symmetric polynomial $b^\sharp$ in these variables whose evaluation
at two copies of each $x_i$ is $b(x)$. To do so, express $b$ in power
sums and replace each by half the corresponding power sum in $2r$
variables. This substitution preserves homogeneity.

\begin{theorem}\label{thm:mult}
For $b\in R_0$, let $\Theta_{r,b}=\Psi_{2r}(H_r b^\sharp)$.
For every tuple $\bd$ of length $r$ one has
\begin{equation}\label{eq:mult}
 \rho_{\bd}(\Theta_{r,b})=\gamma(\bd) M_{\delta^8 b},
 \qquad \gamma(\bd)=\frac{(2r)!}{2^r}
                      \prod_{i=1}^r 2d_i(1-d_i).
\end{equation}
The same element acts by zero on products of fewer than $r$ factors.
If $b$ is homogeneous the element can be chosen homogeneous of shift
$8\cb+\deg b$.
\end{theorem}
\begin{proof}
We adapt the paired-variable argument of \cite[Lemmas 2.4, 2.6 and 2.7]{FKK},
using the sum of the collision orders over all coordinates.
Expand a word by assigning each slot $a$ to a coordinate
$i(a)$. Each term in the Leibniz expansion uses at most $2r$ derivatives
in total, counting derivatives on the $f_a$ and the argument of the
operator. A derivative on $f_a$ is a $t_a$-derivative before substitution
$t_a=x_{i(a)}$. Linear extension gives the same description for arbitrary
inputs of $\Psi_{2r}$. If coordinate $i$ occurs $n_i$ times, the factors of
$H_r$ within equal-coordinate clusters vanish to total order
$\sum_i n_i(n_i-1)=2r+\sum_i(n_i-2)^2$ on substitution.
Only assignments with every $n_i=2$ can contribute. They use all the
derivatives on the within-pair factors, leaving none on the argument,
$b^\sharp$, or the cross factors.

Operators on distinct coordinates commute. For two slots $a<b$
assigned to coordinate $i$, the terms differentiating their
coefficients twice give
$d_i f_a f_b''+d_i^2 f_a'f_b'$. Applied to $(t_a-t_b)^2$ this gives
$2d_i-2d_i^2$. Four squared cross factors per pair of distinct coordinates
give $\delta^8$. There are $(2r)!/(2!)^r$ assignments, giving \eqref{eq:mult}.

For a product of length $a<r$, Cauchy--Schwarz gives
\[
 \sum_{i=1}^a n_i(n_i-1)\ge (2r)^2/a-2r>2r.
\]
Every summand therefore vanishes.
Finally a monomial of total degree $u$ in $2r$ slots gives a word of
shift $u-2r$, and $\deg H_r-2r=8\cb$.
\end{proof}

\subsection{Coordinates of weight one}
At weight one the action factors as $f\pp+f'=\pp M_f$.
We use single slots for these coordinates, adapting
\cite[Section 2.3, in particular Lemma 2.13]{FKK}.
Fix $n\ge1$, $0\le g\le n$ and $M=2n+2$. Take $n$ ordered blocks
$B_i=(u_i,v_i)$ for $i\le g$ and $B_i=(u_i)$ otherwise.
For a symmetric polynomial $b$ in $n$ variables put
\begin{equation}\label{eq:blocksU}
 U_{g,b}=\Psi_{n+g}\left(
 \prod_{i\le g}(u_i-v_i)^2
 \prod_{i<j}\prod_{a\in B_i,\,c\in B_j}(a-c)^M
 \prod_i u_i\cdot b(u_1,\ldots,u_n)\right).
\end{equation}
Here $n$ is fixed, and $\Psi_{n+g}$ reads the slots in block order.

\begin{lemma}\label{lem:singletons}
The element $U_{g,b}$ kills every product of length less than $n$.
For a tuple $\bfla$ of length $n$ with all entries nonzero, put
$G=\{i:\la_i\ne1\}$, $I=G^c$ and
\[
 m_i=1+\mathbf1_{i\in G},\qquad
 h_G=\prod_i x_i\prod_{i<j}(x_i-x_j)^{M m_i m_j},\qquad
 \pp_I=\prod_{i\in I}\pp_{x_i}.
\]
If $g>|G|$ the action vanishes. If $g=|G|$ then
\begin{equation}\label{eq:singletons}
 \rho_{\bfla}(U_{g,b})=g!(n-g)!
 \left(\prod_{i\in G}2\la_i(1-\la_i)\right)\pp_I M_{h_G b},
\end{equation}
which is injective for $b\ne0$.
\end{lemma}
\begin{proof}
If two blocks share a coordinate, the corresponding cross factor
vanishes to order $M>n+g$, beyond the available number of derivatives.
Consequently at least $n$ coordinates are needed, and at length $n$ the
blocks occupy distinct coordinates, one per block. For a fixed assignment both derivatives at a paired
coordinate must hit its internal square. Summing the contributions
there gives $2\la_i(1-\la_i)$ by Theorem~\ref{thm:mult}. Thus each
pair occupies a coordinate in $G$. When $g=|G|$, the remaining slots act at weight one.
In a pure tensor, actions on distinct coordinates commute, so the
derivatives from these single slots can all be placed on the far left.
Linear extension gives \eqref{eq:singletons}, since each surviving assignment
has the same cross factors and the same value of $b$. Every monomial
of $h_G bq$ contains $\prod_{i\in I}x_i$, so $\pp_I$ takes distinct
monomials there to nonzero multiples of distinct monomials.
\end{proof}

\subsection{Comparison and localization}
\begin{proof}[Proof of Theorem~\ref{main:B}]
Let $\phi:\Q_{\bd}\to\Q_{\beq}$ be an intertwiner. Use $n=s$ and
$g=\#\{i:e_i\ne1\}$ in \eqref{eq:blocksU}. For $r<s$, $U_{g,1}$
kills the source and acts injectively on the target, proving vanishing.
This argument also covers the empty product with trivial action.

Suppose $r=s$. The identity $(fh')'=fh''+f'h'$ shows that
$\pp_Z:\Q_{\bd}\to\Q_{\bd^+}$ is equivariant. It is surjective
by polynomial integration. Its kernel is the sum over $i\in Z$ of
the spaces of polynomials independent of $x_i$, as is seen on monomials.
Each space is a shorter product, so $\phi$ factors uniquely through
$\pp_Z$. Thus we may assume all $d_i\ne0$.

Put $G'=\{i:d_i\ne1\}$, $I'=(G')^c$ and $g'=|G'|$. If $g'<g$,
the source action of $U_{g,1}$ is zero and $\phi=0$.
If $g'>g$, the target action of $U_{g',1}$ is zero, so $\phi$ kills
$\pp_{I'}(h_{G'}\Q)$ by \eqref{eq:singletons}.
Choose $b=(x_1\cdots x_n\delta^2)^{4M+2n+2}$. We claim
\[
 \rho_{\bd}(U_{g,b})\Q\subseteq\pp_{I'}(h_{G'}\Q).
\]
Indeed in every surviving assignment the coordinates in $I'$ receive
single slots. Move their derivatives to the far left as in the lemma.
In the remaining expression at most $2n$ derivatives can hit $b(u)$,
and the $u_i$ are assigned bijectively to the coordinates. Thus every
derivative of $b$ occurring there is still divisible after substitution
by $h_{G'}$, whose difference exponents are at most $4M$. Applying
the outer derivatives $\pp_{I'}$ to these multiples proves the inclusion.
Now $\rho_{\beq}(U_{g,b})\phi=0$, forcing $\phi=0$.

If $g'=g$, both actions satisfy
$\rho(U_{g,b})=\rho(U_{g,1})M_b$. Intertwining $U_{g,b}$ on $q$ and
$U_{g,1}$ on $bq$ gives
\[
 \rho_{\beq}(U_{g,1})\big(b\phi(q)-\phi(bq)\big)=0.
\]
Thus $\phi$ is $R_0$-linear. Put $K=\operatorname{Frac}R_0$ and
$K_1=\operatorname{Frac}\Q$. Localizing at nonzero invariants gives
$K_1$, since products of all translates of a nonzero denominator are
invariant. Equivariance extends by the Leibniz rule, as the derivation
part preserves $R_0$ and is the same on both sides.

The fixed field is $K$ and $[K_1:K]=r!$. Adjoining the roots $x_i$
of $\prod_i(t-x_i)$ successively gives the upper bound, and the
$r!$ automorphisms give the lower bound. These automorphisms are
independent over $K_1$ by linear independence of field embeddings.
Thus they form a $K_1$-basis of $\End_K K_1$. Write
$\phi=\sum_\sigma c_\sigma\sigma$. The derivation part of \eqref{eq:density}
commutes with permutations, so extracting the coefficient of $\sigma$ gives
\begin{equation}\label{eq:hermite}
 \sum_i f(x_i)\pp_i c_\sigma+
 c_\sigma\sum_i(e_i-d_{\sigma^{-1}i})f'(x_i)=0\qquad(f\in\C[t]).
\end{equation}
We can now combine the equations for $1,t,\ldots,t^{2r-1}$ over $K_1$.
Hermite interpolation at the distinct $x_i$ prescribes all values and
first derivatives independently. Hence $c_\sigma\in\C$ and
$c_\sigma\ne0$ requires $\sigma\bd=\beq$. The matching permutations
intertwine and are independent on a monomial with distinct exponents.
Composing with the surjection $\pp_Z$ proves \eqref{eq:rigidity}.
Taking $\beq=\bd$ with nonzero entries gives the centralizer.
For an isomorphism of arbitrary products, compose it and its inverse
with differentiation in the zero slots of their respective targets.
Both composites are surjective. The vanishing just proved forces equal
lengths, and \eqref{eq:rigidity} identifies the multisets of $\bd^+$
and $\beq^+$. Equality of the Euler spectra $D+\mathbb N=D'+\mathbb N$
gives $D=D'$, so the numbers of replaced zeros agree as well. The
converse follows by permutation.
\end{proof}

\begin{corollary}\label{cor:strip}
If at least $r$ target weights are nonzero, every intertwiner from $\Q_{\bd}$
takes values in the submodule independent of all zero target slots.
Deleting those slots reduces the answer to \eqref{eq:rigidity}.
\end{corollary}
\begin{proof}
Induct on the number of zero target slots. Differentiating the output
in one such slot gives a map to a target with more than $r$ nonzero
weights. By induction and Theorem~\ref{main:B} it is zero. Apply this
to each zero slot.
\end{proof}

\begin{lemma}\label{lem:artin}
The monomials $\prod_i x_i^{a_i}$, $0\le a_i<i$, form a homogeneous
$R_0$-basis of $\Q$ of maximum degree $\cb$.
\end{lemma}
\begin{proof}
Adjoin $x_r,x_{r-1},\ldots,x_1$ to $R_0$. Each $x_i$ satisfies a
degree-$i$ monic polynomial on the remaining roots, obtained by monic
division. Hence the monomials span. Independence follows from
$[K_1:K]=r!$.
\end{proof}

\subsection{Finite jets and the shift of degree}
\begin{theorem}\label{thm:effective}
Assume the hypotheses of Theorem~\ref{main:B}. Write $\ell_0=D-D'$
and let $a,b\ge0$. If $\ell_0\notin\mathbb Z$, then
$\Hom_{\Wit}(J_a(\bd),J_b(\beq))=0$. Otherwise suppose
$b\ge\bnd_r+\ell_0$. The same vanishing holds unless $r=s$ and
$\sigma\bd^+=\beq$ for some $\sigma$. In the latter case put $z=|Z|$.
\begin{itemize}
\item If $r=1$ or $a\ge b+z$, all maps in \eqref{eq:rigidity}
descend and give the entire jet Hom space.
\item If $r\ge2$ and $a<b+z$, the jet Hom space is zero except when
$r=2$, $e_1=e_2$ and $a=b+z-1$. In that case it is the line induced by
$(1-(-1)^b(12))\pp_Z$.
\end{itemize}
\end{theorem}
\begin{proof}
By Theorem~\ref{thm:stab} and \eqref{eq:rigidity}, only the ideal
condition in \eqref{eq:mixedjets} remains to be tested in the matching
case, where $\ell_0=-z$. For $r=1$ the ideals are zero.
For $r\ge2$ and each $i$, take $x_j$ with $j\ne i$ as base variable.
In the resulting difference coordinates, $\pp_i$ differentiates in
$x_i-x_j$ alone. Integrating monomials in this variable gives
$\pp_i I_r^m=I_r^{\max(0,m-1)}$ for $m\ge0$. Consequently
\[
 \pp_Z I_r^{a+1}=I_r^d,\qquad d=\max(0,a+1-z).
\]
If $d>b$ every map descends. Otherwise write the map as $\omega\pp_Z$
with $\omega$ a linear combination of matching permutations.
Splitting off the mean variable $\sum x_i/r$, we see that descent
is equivalent to $\omega$ killing $\Sym^j W$ for $d\le j\le b$,
where $W$ is the standard representation on differences.

For $r\ge3$, $b\ge\bnd_r-z\ge\cb+2$. By \eqref{eq:hook} below,
every irreducible type first occurs in some degree $j\le\cb$.
Multiplying its first copy by a nonzero invariant of degree $b-j$
embeds it in $\Sym^b W$. Such invariants exist since the centered
power sums of degrees two and three are nonzero and $b-j\ge2$.
Hence $\omega=0$. For $r=2$, $\Sym^j W$ has character
$\operatorname{sgn}^j$. Two consecutive degrees force $\omega=0$,
as does a single degree if only one permutation matches. When both
match and $d=b$, the kernel is exactly the stated line.
\end{proof}

The dependence on the shift cannot be omitted. Take $k\ge1$,
$s>r$ and all weights outside
$\{0,1\}$ with $D=D'+k$. Diagonal restriction followed by
$g\mapsto (x_1-x_s)^k g(x_s)\bmod I_s^{k+1}$ gives a nonzero map to
$J_k(\beq)$ since $f(x_1)-f(x_s)\equiv f'(x_s)(x_1-x_s)\pmod{I_s^2}$.

For $k\ge\bnd_r$ and all $d_i\ne0$, Theorems~\ref{main:A},
\ref{main:B} and~\ref{thm:jets} give
$E_k\simeq\End_{\Vir}\Z\simeq\C[\weightgroup]$ by group inversion.

\section{Mixed weights and integral intertwiners}\label{sec:mixed}
\subsection{Splitting off zero weights}
If $d_i=0$, let $\bd^{\hat i}$ be the tuple obtained by deleting
slot $i$ and $\bd^{i+}$ the tuple obtained by changing $d_i$ to one.

\begin{lemma}\label{lem:splitzero}
If $r\ge2$, the sequence
\[
 0\longrightarrow\Q_{\bd^{\hat i}}\longrightarrow\Q_{\bd}
 \xrightarrow{\pp_i}\Q_{\bd^{i+}}\longrightarrow0
\]
splits over $\Wit$. A section for every $j\ne i$ is
$I_{ij}h=\int_{x_j}^{x_i}h(x_1,\ldots,t,\ldots,x_r)\,dt$.
\end{lemma}
\begin{proof}
The kernel consists of polynomials independent of $x_i$, and
$\pp_i I_{ij}h=h$. In slot $i$ the integrand action is
$\pp_t(f(t)h)$. Its integral is
$f(x_i)h|_{t=x_i}-f(x_j)h|_{t=x_j}$, exactly the two terms obtained
by differentiating the limits in $\vf_f^{\bd}I_{ij}h$.
All other terms pass under the integral, including $d_j f'(x_j)h$.
\end{proof}

\begin{proof}[Proof of Theorem~\ref{main:C}]
Set $M_a=\Q_{(\bfla,1^a)}$. In each application of
Lemma~\ref{lem:splitzero}, take the same nonzero slot as the lower
endpoint. Each choice of $a$ zero slots to differentiate gives a copy
of $M_a$, hence the multiplicity $m_a$. By Theorem~\ref{main:B}, the $(b,a)$ block
$\Mat_{m_b\times m_a}(\Hom_{\Wit}(M_a,M_b))$ vanishes for $a<b$,
and the diagonal blocks are $\Mat_{m_a}(\C[G_a])$. Projection
to the diagonal has semisimple image, so its nilpotent kernel is the
radical. Each simple module is inflated from a diagonal block and has
the form $\C^{m_a}\ot V$ with $V$ simple over $\C[G_a]$.

If $n=1$ and $a>0$, translation equivariance determines a map
$M_a\to M_0$ by evaluation at zero. By $V_0$, this functional is
supported in degree $-a$, so it vanishes. This isolates the first block.
Put $b=0$ for $n\ge2$ and $b=1$ for $n=1$. If $p>b$, successively
integrate the last $p-b$ unit slots between the first two coordinates
of $M_b$. Each step intertwines by Lemma~\ref{lem:splitzero} followed
by setting the resulting zero slot equal to the upper endpoint,
which preserves weights by the chain rule. The composite sends $1$ to
$(x_2-x_1)^{p-b}$, so $J^{p-b}\ne0$. Triangularity gives the matching
upper bound, and for $p\le b$ the radical vanishes.
\end{proof}

\begin{corollary}\label{cor:purezero}
Write $N_a=\Dens_1^{\ot a}$. Then
\[
 \Q_{(0^r)}\simeq\Dens_0\oplus N_1^{\oplus(r-1)}
   \oplus\bigoplus_{a=2}^r N_a^{\oplus\binom ra}.
\]
The semisimple quotient is
$\C\times\Mat_{r-1}(\C)\times\prod_{a=2}^r\Mat_{\binom ra}(\C[S_a])$,
omitting zero multiplicities. The radical consists of all off-diagonal
blocks and has nilpotence index $\max(2,r-1)$ for $r\ge2$, and one
for $r=1$.
\end{corollary}
\begin{proof}
Keep one zero as lower endpoint for the other $r-1$ slots. This gives
$\Dens_0$ and $\binom{r-1}a$ copies of $\Dens_0\ot N_a$ for $a\ge1$.
Splitting $\Dens_0\ot N_a$ as $N_a\oplus N_{a+1}$ gives the stated
multiplicities by Pascal's identity. Evaluation at zero rules out
nonzero maps from $N_a$ to $\Dens_0$. The only
maps between distinct types involving $\Dens_0$ or $N_1$ are multiples
of $\pp:\Dens_0\to N_1$ by Theorem~\ref{main:B} and the same evaluation
test. Since $\End_{\Wit}\Dens_0=\C$ by degree and translation, this
sector contributes a square-zero radical for $r\ge2$. For $a\ge2$
the triangular argument and successive integrations above apply.
\end{proof}

\subsection{Integral bases for weights zero and one}
To prove Theorem~\ref{main:D}, suppose that $\bd$ has $u$ ones and $p$
zeros and $\beq$ has $n$ ones and $s-n$ zeros. Write $y_1,\ldots,y_s$
for the target variables. Choose a subset $B\subseteq Z$ of size $b$.
Apply $\pp_B=\prod_{i\in B}\pp_{x_i}$ to the input, then set
$x_i=y_1$ for $i\in Z\setminus B$.
The $m=u+b$ remaining variables have weight one. Discard choices with $m<n$.

Assign a distinct remaining variable to each $y_j$ of weight one and
set it equal to $y_j$. Distribute the other $m-n$ variables into $s-1$
ordered lists. For the list $(i_1,\ldots,i_h)$ in position $j$, integrate
over $y_j<x_{i_1}<\cdots<x_{i_h}<y_{j+1}$ with ordinary volume measure.
These integrals, initially for real $y_1<\cdots<y_s$, give polynomials
by successive antidifferentiation. Empty lists require no integration.
For $s=1$ one must have $m=n$.

\begin{theorem}\label{thm:chambers}
These operators form a basis of $\Hom_{\Wit}(\Q_{\bd},\Q_{\beq})$.
For fixed source, denote its dimension by $D_n(s)$. Then
\begin{equation}\label{eq:chambers}
 D_n(s)=\sum_{\substack{0\le b\le p\\m=u+b\ge n}}
 \binom pb m!\,N_s(m-n),\qquad
 N_s(k)=
 \begin{cases}
 \binom{k+s-2}{k},&s\ge2,\\
 \one_{k=0},&s=1 .
 \end{cases}
\end{equation}
In particular, writing $a^{\overline b}=\prod_{j=0}^{b-1}(a+j)$, we have
\[
 \dim\mathscr E_\infty(0,\ldots,0)=
 \sum_{b=0}^r\binom rb(r-1)^{\overline b},
 \qquad\text{giving }1,5,49,685,12341\text{ for }1\le r\le5.
\]
\end{theorem}
\begin{proof}
Differentiation intertwines weights zero and one. Substitution adds
weights by the chain rule, so each assigned endpoint receives weight
one even if other variables of weight zero are set equal to it.
In each integrated variable the action is $\pp_i(f(x_i)\,\cdot\,)$.
On an internal face $x_i=x_k$ the normal flux vanishes since
$f(x_i)=f(x_k)$. The outer faces give exactly the moving-limit terms
in $\sum_j f(y_j)\pp_{y_j}$, proving equivariance. For fixed $B$,
order the $m$ labels and assign the first $n$ to the prescribed endpoints
in index order. Choosing the lengths of the remaining lists gives
$m!N_s(m-n)$ operators in all.

Fix real $a_1<\cdots<a_s$ and evaluate at $y=a$. To isolate $B$, test
on $\prod_{i\in B}(x_i-a_1)h$, with $h$ arbitrary in the $m$ remaining
variables. Any different subset differentiates an absent variable or
sets a surviving factor to zero. For $B$ itself, differentiation acts
on $h$ by $\prod_{i\in B}(1+(x_i-a_1)\pp_i)$, invertible on translated
monomials. The resulting measures on $[a_1,a_s]^m$ are supported up to
null sets on disjoint regions. Each point there determines the assigned
labels by equality with the endpoints and the lists by strict order.
This includes point masses when $m=n$. Polynomial density in continuous
functions on the box proves independence.

For the upper bound first take $n=0$. An intertwiner $T$ is determined
by $q\mapsto (Tq)(a)$. Indeed, if this functional vanishes, differentiate
$T\vf_f q=\sum_j f(y_j)\pp_{y_j}Tq$ successively at $a$. At each step
lower derivatives vanish by induction and the values $f(a_j)$ are
arbitrary, so every derivative vanishes. The functional annihilates
the action of $P_a(t)\C[t]\pp_t$, where $P_a(t)=\prod_j(t-a_j)$.
Filtering by degree, the associated graded of this image span contains
the action image of $\mathfrak l_s=t^s\C[t]\pp_t$, by taking leading
terms of $P_a(t)t^k$ acting on homogeneous inputs. Hence $D_0(s)$ is
bounded by the dimension of the $\mathfrak l_s$-coinvariants. Under
$\mathfrak l_s$ each zero slot splits as $\C\oplus x\C[x]$, with the
second summand isomorphic by differentiation to $\Dens_1$.

For $m$ weight-one slots we bound the coinvariant dimension by
$A(s,m)=(s-1)^{\overline m}$ even with a monomial twist
$g=\prod_i x_i^{c_i}$, $c_i\in\mathbb N$, in \eqref{eq:twist}.
Write $U_f^g$ for this action, allowing $f=t$ when $s=1$,
and induct on $s+m$. The case $m=0$
is immediate. For $s=1$ and $m>0$ the twisted Euler operator has
strictly positive eigenvalues. Otherwise put $S=\prod_i x_i$ and
$P(t)=\prod_i(t-x_i)$.
The image span contains $S U_f^{gS}h$ for every $f\in t^{s-1}\C[t]$.
Indeed $U_f^g(Sh)=S U_f^{gS}h$ handles $f\in t^s\C[t]$. For the
missing power use \eqref{eq:div} with
$F=t^{s-1}(P(0)-P(t))h$, divisible by $t^s$. Substitution followed
by differentiation gives $(-1)^m S U_{t^{s-1}}^{gS}h$.

Thus the image of $(S)$ in the coinvariants has dimension at most
$A(s-1,m)$ by induction. Filter the quotient by $(S)$ using the
ideals $(x_1\cdots x_i)$ for $0\le i\le m$. Each successive quotient
has $m-1$ variables with a monomial twist. Indeed, divide by
$x_1\cdots x_{i-1}$, incorporating these factors into $g$, then set
$x_i=0$, where $f(0)=f'(0)=0$. Right exactness of coinvariants gives
the bound $A(s-1,m)+mA(s,m-1)=A(s,m)$. Summing over the choices of
nonconstant zero slots proves \eqref{eq:chambers} for $n=0$, since
$A(s,m)=m!N_s(m)$.

For $s\ge2$ and $n<s$, apply $\Hom_{\Wit}(\Q_{\bd},-)$ to the split
sequence of Lemma~\ref{lem:splitzero} in a zero target slot.
Thus $D_{n+1}(s)=D_n(s)-D_n(s-1)$.
For $s=n=1$, evaluation at zero determines $T$ by translation
equivariance and $V_0$ forces this functional to be supported in
degree $1-u$. The bounds for $u=0,1,>1$ are respectively $p,1,0$,
all attained by the operators above. The formula follows by induction
using $N_s(k)-N_{s-1}(k)=N_s(k-1)$ with $N_s(-1)=0$.
\end{proof}

\subsection{Composition and powers of the radical}
For weights in $\{0,1\}$ the splittings above reduce the calculation
of products to compositions between the $N_a$, together with scalars
and the arrow $\Dens_0\to N_1$. In the chamber basis, composition
between the $N_a$ is given by signed shuffles.

\begin{proposition}\label{prop:shuffle}
For basis maps $N_a\to N_b\to N_c$ of Theorem~\ref{thm:chambers},
order the intermediate labels by the second map, including its
integrated labels. Whenever a gap of the first map has its endpoints
reversed in this order, reverse its list and multiply by $(-1)^l$
for its length $l$. Insert each list between its endpoints in all
possible ways preserving the given orders. The composite is the sum
of the resulting basis maps with the accumulated sign.
\end{proposition}
\begin{proof}
Fix increasing real final coordinates. The second chamber orders all
intermediate values outside a null set. Reversing the limits in an
iterated integral reverses its list with the indicated sign, by
successive reversal of the $l$ integrations and Fubini's theorem.
The remaining inequalities partition the domain up to null sets by
the indicated total orders. All intermediate labels are themselves
source labels, so each region is precisely a final chamber. Polynomial
continuation gives the identity everywhere.
\end{proof}

Consequently for $j\ge1$ the $j$th radical power on a zero--one product
consists of all blocks $N_a\to N_b$ with $a-b\ge j$ and, only for
$j=1$, the blocks $\Dens_0\to N_1$. Indeed any product of $j$ strict
blocks has this form. Conversely a chamber with $a>b$ factors into
$a-b$ successive single integrations. First integrate any unassigned
label between its two neighbours in the chamber order, taking the
remaining labels in that order. Continue until only the assigned
labels remain. Every intervening length occurs in the decomposition,
so these factors can be placed in individual matrix entries.

\section{The filtered action and its commutant}\label{sec:blocks}
Let $r\ge2$. The unital algebra $\cA_k\subseteq\End_\C F_k$ generated
by translation and the coefficients $\coef{j}$ of $L_\la$ has
generators $X,\Del_0,\Del_1,\ldots$ and commutant $E_k$.
Equip $\End_\C F_k$ with the finite topology, in which a basic
neighbourhood of an operator specifies its values on finitely many
vectors. Both commutants and the sets of operators preserving a fixed
subspace are closed. Write $\bA_k$ for the closure of $\cA_k$ and use
primes for commutants. For equal weights let $\rho_k$ denote the
permutation action in the shifted variables and put
$\mathcal B_k=\rho_k(\C[S_r])$.

For arbitrary weights we describe $\bA_k$ one homogeneous block at a
time. Away from resonance a finite quiver determines both $E_k$ and
the condition for $\bA_k=E_k'$.

\subsection{Homogeneous blocks}
Write $U_n=F_k\cap\Z_n$, so that $F_k=\bigoplus_{n\ge0}U_n$.
The $(b,a)$ block of an operator is its restriction to $U_a$
followed by projection onto $U_b$.

\begin{theorem}\label{thm:windowblocks}
A linear operator on $F_k$ lies in $\bA_k$ if and only if each
$(b,a)$ block lies in the span of the restrictions to $U_a$ of
\begin{equation}\label{eq:pbw}
  X^{b-a+|\nu|}\Del_{\nu_1}\cdots\Del_{\nu_t},
  \qquad \nu_1\ge\cdots\ge\nu_t\ge1,\qquad
  \max(0,a-b)\le|\nu|\le a .
\end{equation}
The empty partition is allowed. Blocks may be chosen independently
provided they define an operator on the algebraic direct sum.
\end{theorem}
\begin{proof}
By the commutation relations, every word is a linear combination of
ordered words with powers of $X$ on the left, followed by powers of
$\Del_0$ and then by operators of positive index. On $U_a$ the latter
vanish if their total index exceeds $a$. Otherwise $\Del_0$ acts by
a scalar determined by $a$ and that index. This proves necessity for
$\cA_k$, and hence for its closure by testing on a basis of $U_a$.

Conversely, fix finitely many source degrees. Polynomial interpolation
in $E$ gives the projections onto the corresponding summands of their
direct sum. For each source only finitely many target blocks are nonzero.
Each word in \eqref{eq:pbw} shifts degree by $b-a$. Composing the given
linear combinations with the source projections and summing therefore
realizes the operator on any prescribed finite set of vectors.
\end{proof}

\subsection{Multiplicity spaces away from resonance}
Assume in this subsection that
\begin{equation}\label{eq:reg}
                     2D\notin\mathbb Z_{\le0}.
\end{equation}
Write $\hwt_j=\ker(\Del_1:\Z_j\to\Z_{j-1})$, taking $\Z_{-1}=0$.
These are lowest vectors for the three operators $X,\Del_0,\Del_1$.
They need not be singular for all positive indices.

\begin{lemma}\label{lem:sl}
For $u\in\hwt_j$ and $a\ge1$,
\[
 \Del_1 X^a u=a(2D+2j+a-1)X^{a-1}u.
\]
There are decompositions
$\Z_j=\hwt_j\oplus X\Z_{j-1}$ and
$F_k=\bigoplus_{j=0}^k\C[X]\ot\hwt_j$, with $\dim\hwt_j=h_j$.
The projection to $\hwt_j$ in degree $j$ is
\begin{equation}\label{eq:proj}
 \pi_j=\sum_{l=0}^j\frac{(-1)^lX^l\Del_1^l}
                          {l!\,\fall{2D+2j-2}{l}},
 \qquad \fall{a}{l}=a(a-1)\cdots(a-l+1).
\end{equation}
\end{lemma}
\begin{proof}
The first identity follows from $[\Del_1,X]=2\Del_0$. By induction on
$j$, it makes $\Del_1$ an isomorphism from $X\Z_{j-1}$ onto
$\Z_{j-1}$. This gives the decompositions and dimensions. In
$\Del_1\pi_j$ successive terms cancel by
$\Del_1 X^l v=X^l\Del_1v+l(2D+2j-l-1)X^{l-1}v$
for $\deg v=j-l$. The result is the identity modulo $X\Z_{j-1}$,
proving the formula. All required factors are nonzero by \eqref{eq:reg}.
\end{proof}

Form a directed graph with vertex spaces $\hwt_0,\ldots,\hwt_k$.
For $0\le i\le j-2$ attach the arrow
\begin{equation}\label{eq:arrow}
 B_{ij}=\pi_i\Del_{j-i}|_{\hwt_j}:\hwt_j\longrightarrow\hwt_i .
\end{equation}
Let $\mathcal P_{ij}$ be the span of compositions along directed paths
from $j$ to $i$, including the identity for $i=j$, and zero when there
is no path. We take this span in $\Hom_\C(\hwt_j,\hwt_i)$, so all
linear relations among the compositions hold in $\mathcal P_{ij}$.

\begin{theorem}\label{thm:path}
Under \eqref{eq:reg} the closure and its commutant in the preceding
coordinates are
\begin{align}
 \bA_k&=\bigoplus_{0\le i\le j\le k}
       \End_\C(\C[X])\ot\mathcal P_{ij},\label{eq:path}\\
 E_k&\simeq\{(C_j)_{j=0}^k:C_j\in\End\hwt_j,\
                   C_i B_{ij}=B_{ij} C_j\ \text{for every arrow}\}.
                   \label{eq:quiver}
\end{align}
The first formula denotes block matrices with ordinary composition.
Moreover $\cS_j$ is the common kernel of all arrows out of $j$.
\end{theorem}
\begin{proof}
On a fixed total degree $n$, the operator $X\Del_1$ acts on
$X^{n-j}\hwt_j$ by $(n-j)(2D+n+j-1)$. Two such eigenvalues at
distinct $i,j$ differ up to sign by $(i-j)(2D+i+j-1)$, nonzero by
\eqref{eq:reg}. Interpolating in $E$ and then in $X\Del_1$ puts the
individual copy projections in the closure. Powers of $X$ and $\Del_1$
move between any two copies at one vertex, with nonzero scalar multipliers.
Thus all matrix units on the $\C[X]$ factor tensored with the identity
are in the closure. Projecting $\Del_{j-i}|_{\hwt_j}$ onto $\hwt_i$
gives $B_{ij}$. Taking sums and products and then passing to the closure
gives the inclusion of the right side of \eqref{eq:path} in $\bA_k$.

For the reverse inclusion take $u\in\hwt_j$ and $m\ge2$.
The component of $\Del_m u$ in $X^a\hwt_i$, $i=j-m-a$, is recovered,
up to a nonzero scalar, by applying $\pi_i\Del_1^a$ and restoring $X^a$.
The identity
\[
 \Del_1^a\Del_m u=(-1)^a m_a\,\Del_{m+a}u,\qquad
 m_a=(m-1)m\cdots(m+a-2)
\]
follows by commutation, with $m_0=1$. Hence the component uses just the
arrow $B_{ij}$. On $X^b u$, commute past $X$ by
$[\Del_m,X]=(m+1)\Del_{m-1}$. This produces only the allowed blocks.
The resulting block condition is closed, as can be checked on each pair
of copies. This proves equality and the common-kernel assertion.
Commuting with the diagonal copy matrix units forces the form
$\id_{\C[X]}\ot C_j$ at every vertex. Commuting with the arrows now gives
exactly \eqref{eq:quiver}.
\end{proof}

In particular the diagonal blocks of the closure are independent full
endomorphism algebras on the polynomial factors. The off-diagonal part
is a nilpotent ideal, since every nonidentity path lowers the vertex by
at least two. In the finite-dimensional algebra with blocks
$\mathcal P_{ij}$ it is the Jacobson radical, as the quotient is
$\C^{k+1}$. The radical of the commutant $E_k$ may have a different
structure.

\begin{corollary}\label{cor:double}
Under \eqref{eq:reg}, put $U=\bigoplus_{i=0}^k\hwt_i$ with its
$E_k$-action from \eqref{eq:quiver}. Then $\bA_k=E_k'$ if and only if
$\mathcal P_{ij}=\Hom_{E_k}(\hwt_j,\hwt_i)$ for every $i,j$.
\end{corollary}
\begin{proof}
In $F_k=\C[X]\ot U$, the algebra $E_k$ acts on the finite-dimensional
second factor alone. Thus the $(i,j)$ block of its commutant is
$\End_\C(\C[X])\ot\Hom_{E_k}(\hwt_j,\hwt_i)$.
Compare with \eqref{eq:path}.
\end{proof}

\subsection{The commutant of the permutation action}
\begin{proposition}\label{prop:failure}
For equal weights and $k\ge2$, $\bA_k\subsetneq\mathcal B_k'$.
For arbitrary nonzero individual weights and $k\ge2$, no action of a
finite group $G$ on $F_k$ satisfies $\bA_k=\End_{\C[G]} F_k$.
\end{proposition}
\begin{proof}
Set $q=\sum_i(z_i-X/r)^2$. The map $f\mapsto f(0)q$ commutes with
permutations. It takes $\one$ outside $F_0$ since $q(t,-t,0,\ldots,0)=2t^2$
at $X=0$. The action algebra and its closure preserve $F_0$.

For the second assertion, a finite group action over $\C$ decomposes as
$\bigoplus_V U_V\ot V$, with $V$ irreducible and $U_V$ possibly infinite
dimensional. Its commutant is $\prod_V\End_\C U_V$ over the occurring
types. The representation of this algebra is a direct sum of simple
modules. Thus if it were $\bA_k$, the invariant subspace $F_0$ would
have an invariant complement. The resulting projection $\pi$ onto $F_0$
would preserve degree and commute with multiplication by $X$.
Write $\pi(z_i)=b_i X$ and $\pi(z_i^2)=c_i X^2$. Use
\[
 \begin{aligned}
 L_\la z_i&=(X+(D+1)\la)z_i+d_i\la^2,\\
 L_\la z_i^2&=(X+(D+2)\la)z_i^2+(1+2d_i)\la^2 z_i+d_i\la^3.
 \end{aligned}
\]
Comparison gives $Db_i=Dc_i=d_i$ and $(1+2D)c_i=(1+2d_i)b_i$.
If $D=0$ this is impossible. Otherwise $b_i=c_i\ne0$, hence every
$d_i=D$. Summing yields $D=rD$, a contradiction.
\end{proof}

For $r\ge3$ and $k\ge2$, the filtration-preserving operators in
$\mathcal B_k'$ still form a strictly larger algebra than $\bA_k$.
Indeed, the degree-two symbol space has both a trivial summand and
a nontrivial complement. The projection onto
the former, extended by zero on the other relative degrees in the coordinates
$z_i-X/r$, preserves the filtration and commutes with $S_r$. On the associated
graded the conformal operators act as the identity on each multiplicity factor
tensored with an operator on the rank-one module. Such a projection cannot
be in their closure.

\subsection{The first two orders}
\begin{proposition}\label{thm:first}
For $n=r-1$ the first commutant is
\[
 E_1\simeq\{(b,C)\in\C\times\End P:Ce=be,\ \ell C=b\ell\}.
\]
Its dimension is $1+n^2$ for $\ell\ne0$ and $1+n+n^2$ otherwise.
At equal nonzero weights it is the permutation image.
\end{proposition}
\begin{proof}
In degrees zero and one write $\one\mapsto b\one$, $y_c\mapsto y_{Cc}$.
Since $y_e=X$ and $L_\la y_c=(X+(D+1)\la)y_c+\la^2\ell(c)\one$,
these are exactly the constraints. If $\ell=0$ only the line $\C e$
is prescribed. If $D\ne0$ the splitting $P=\C e\oplus\ker\ell$
gives $\C\oplus\Mat_n(\C)$, the two permutation blocks for equal
weights~\cite{FH,James}. If $D=0$ but $\ell\ne0$, use a basis
adapted to $\C e\subset\ker\ell\subset P$. The matrix is block upper
triangular with diagonal $b,B,b$, $B\in\Mat_{r-2}(\C)$, and arbitrary
upper blocks. This gives the dimensions, and in particular the dual
numbers at weights $(1,-1)$.
\end{proof}

\begin{proposition}\label{thm:second}
For equal weights $\D\ne0$ write $W=\Span\{y_i=z_i-X/r\}$,
$S=\Sym^2 W$, $n=r-1$, $s=\dim S$, $u_i=e_i-e/r$.
Put $\tau(q)=\sum_i q(u_i)$ and $h(q)=\sum_i q(u_i)y_i$ for $q\in S$.
If $D\ne-1$, then
\[
 E_2\simeq\End W\times\{Q\in\End S:Q\ker\tau\subseteq\ker\tau\}.
\]
For all $D\ne0$ the dimension is $n^2+1+s(s-1)$, except that it is
three at $r=2,D=-1$.
\end{proposition}
\begin{proof}
Put $h_*=0$ unless $D=-1$, when $h_*=h$. Lift $q$ to
$\widehat q=q-X^2\tau(q)/r-Xh(q)/(D+1)$, omitting the last term
at $D=-1$. In \eqref{eq:polynomial} the shift of $y$ in slot $i$
is $\la u_i$. The terms beyond $(X+(D+2)\la)q$ are
$\la^2(h(q)+X\tau(q)/r)+\D\la^3\tau(q)$.
For $X^2$ and $Xw$, $w\in W$, the corresponding terms are
$(1+2D)X\la^2+D\la^3$ and $(D+1)w\la^2$. Hence the remainder on
$\widehat q$ is $\la^2(h_*(q)-2DX\tau(q)/r)$.

An endomorphism acts by $b$ on $\one$, by $P$ on $W$ and sends
$\widehat q$ to $\widehat{Qq}+X Rq$, $R:S\to W$.
Indeed a further $X^2$ component is ruled out by the cubic coefficient.
The quadratic coefficient gives exactly $\tau Q=b\tau$ and
$h_* Q+(D+1)R=P h_*$. Thus for $D\ne-1$, $R=0$ and $b$ is
determined by $Q$. For $D=-1$ and $r\ge3$, $(\tau,h)$ is onto since
$\sum y_i^2$ maps to $(r-1,0)$ and $h(y_i^2)=(1-2/r)y_i$.
We obtain $1+n^2+s(s-r)+sn$ parameters. For $r=2,D=-1$ one has
$h=0$ and $b,P,R$ are free.
\end{proof}

\begin{proposition}\label{prop:bicomm}
For equal weights, $r\ge3$ and \eqref{eq:reg}, one has
$\bA_2=E_2'\subsetneq\mathcal B_2'$.
\end{proposition}
\begin{proof}
The sole arrow in Theorem~\ref{thm:path} is
$B_{02}:\hwt_2\to\hwt_0=\C$. Proposition~\ref{thm:second} implies
that $B_{02}\ne0$.
Write $\hwt_2=\C v\oplus K$, where $B_{02}v=1$ and $K=\ker B_{02}\ne0$.
Then $E_2$ acts on $\hwt_0,\hwt_1,\hwt_2$ by
$b,P,\left(\begin{smallmatrix}b&0\\ c&T\end{smallmatrix}\right)$
with $b,P,c,T$ arbitrary. Commuting with every $T$ and $c$ forces a
scalar on $\hwt_2$, permits only multiples of $B_{02}$ from $\hwt_2$
to $\hwt_0$, and forbids the opposite block. The isolated vertex
$\hwt_1$ contributes only scalars. Restoring the polynomial factors
gives exactly \eqref{eq:path}. Strictness follows from
Proposition~\ref{prop:failure}.
\end{proof}

\section{Symmetric-group types and sharp stabilization}\label{sec:range}
In this section $r\ge2$ and $d_i=\D$ for all $i$. Translation shifts are absorbed
in $z_i$. Write $W=P/\C e$ and
$b(\gamma)=\sum_{i\ge1}(i-1)\gamma_i$ for a partition $\gamma$ of $r$.
Let $h(u)$ denote the hook length of a box of its diagram.

\subsection{The first faithful order}
\begin{proposition}\label{thm:faith}
The multiplicities $m_{\gamma,j}=[\Sym^j W:S^\gamma]$ satisfy
\begin{equation}\label{eq:hook}
 \sum_{j\ge0}m_{\gamma,j}t^j
 =\frac{\sum_{T\in\operatorname{SYT}(\gamma)}t^{\operatorname{maj}(T)}}
        {\prod_{i=2}^r(1-t^i)}
 =\frac{t^{b(\gamma)}(1-t)}
        {\prod_{u\in\gamma}(1-t^{h(u)})}.
\end{equation}
The type $S^\gamma$ occurs in $F_k$ precisely for $k\ge b(\gamma)$.
The action of $\C[S_r]$ is faithful precisely for $k\ge\cb$.
\end{proposition}
\begin{proof}
In the polynomial ring on the permutation representation the graded
multiplicity is $s_\gamma(1,t,t^2,\ldots)$. Indeed the ring is the
tensor power of $\C[x]$ with graded basis $1,x,x^2,\ldots$, so this
follows by the usual Schur functor decomposition, degree by degree.
Removing the invariant linear variable multiplies its series by $1-t$.
The principal specialization and the major-index hook formula
\cite[Chapter 7, Sections 19 and 21]{Sta} give \eqref{eq:hook}.
The free summands in relative coordinates give the occurrence criterion.
The maximum of $b(\gamma)=\sum_i\binom{\gamma_i'}2$ is $\cb$, attained by
the sign partition. The complex group algebra acts faithfully exactly
when every simple block occurs.
\end{proof}

\subsection{The obstruction from the sign representation}
\begin{lemma}\label{lem:signfree}
Let $\delta=\prod_{i<j}(x_i-x_j)$, let $p_a=\sum_i x_i^a$, and let
$0\le n\le r$. For general $\D$ the vectors
\[
 V_{\nu_1}\cdots V_{\nu_l}\delta,\qquad
 \nu_1\ge\cdots\ge\nu_l\ge1,\quad \sum\nu_i=n,
\]
form a basis of the alternating subspace of $\Q_{\cb+n}$. At $n=0$
use the empty word.
\end{lemma}
\begin{proof}
The alternating space equals $\delta(R_0)_n$. For $n\le r$ the products
$p_{\nu_1}\cdots p_{\nu_l}$ indexed by the indicated partitions form a
basis, since $p_1,\ldots,p_r$ freely generate $R_0$. Divide each word
by $\D^l$ and specialize $\D^{-1}$ to zero. The result is
$\prod_i(\nu_i+1)\,\delta\prod_i p_{\nu_i}$, a basis.
The finitely many determinants for $0\le n\le r$ therefore vanish
at only finitely many weights.
\end{proof}

\begin{theorem}\label{thm:gap}
For every common weight $\D$, throughout $\cb\le k\le\cb+r$ one has
\begin{equation}\label{eq:signlow}
 \dim E_k\ \ge\ r!-1+\binom{\cb+r-2}{r-2}.
\end{equation}
For $r\ge3$ the inclusion $\rho_k(\C[S_r])\subset E_k$ is strict in
this interval. Consequently $K_r(\D)\ge\cb+r+1$ for $r\ge3$.
\end{theorem}
\begin{proof}
First take $\D$ general as in Lemma~\ref{lem:signfree}. Choose any $v\in\Q_{\cb}$ with $V_{-1}v=\sum_i\pp_{x_i}v=0$.
In the degree window of Lemma~\ref{lem:window} project the source
to its alternating part, and on that part use the rule
\[
 V_{\nu_1}\cdots V_{\nu_l}\delta\longmapsto
 V_{\nu_1}\cdots V_{\nu_l}v.
\]
This is well defined by Lemma~\ref{lem:signfree}. It commutes with all
positive modes whose endpoints lie in the window. Indeed a word in
positive modes can be ordered by the Witt brackets, with every term of
the same total shift, and the ordered words are independent on the
source generator within this interval. The degree operator agrees on
both sides. Commuting $V_{-1}$ to the right uses
$[V_{-1},V_m]=(m+1)V_{m-1}$, and ultimately kills both generating
vectors. Terms in $V_0$ act by the same degree-dependent scalars.
The alternating projection commutes with all modes because the weights
are identical. Hence the rule defines an element of $E_k^{\op}$.

Evaluation at $\delta$ identifies the space of these maps with the
$h_{\cb}$-dimensional space of forms of degree $\cb$ in $r-1$
independent differences. Its intersection with the image of the
group algebra is precisely the sign block, spanned by the map with
$v=\delta$. Since the $r!$ permutation operators are independent,
we obtain \eqref{eq:signlow} for general $\D$. For each fixed $k$,
upper semicontinuity of the kernel dimension in Lemma~\ref{lem:window}
extends the bound to every $\D$. If $r\ge3$, then $h_{\cb}>1$.
\end{proof}

\subsection{The relation in degree \texorpdfstring{$r+1$}{r+1}}
The first Newton relation among the power sums yields a derivation
whose commutant over $R_0$ is the permutation algebra.
Write $p_m=\sum_i x_i^m$ and let $e_m$ be the elementary symmetric
polynomials, with $e_0=1$.

\begin{theorem}\label{lem:rigidfield}
Define $F(t)\in R_0[t]$ and a derivation $Y$ of $\Q$ by
\begin{equation}\label{eq:field}
 F''(t)=(-1)^r\prod_{i=1}^r(t-x_i),\qquad F(0)=F'(0)=0,\qquad
 Y=\sum_i F(x_i)\pp_{x_i}.
\end{equation}
Then $\{u\in\End_{R_0}(\Q):uY=Yu\}=\C[S_r]$.
\end{theorem}
\begin{proof}
The inclusion from right to left follows from symmetry.
As in the proof of Theorem~\ref{main:B}, localization gives a unique
expression $u=\sum_{\sigma\in S_r}c_\sigma\sigma$ with rational
coefficients. The commutation identity extends to fractions since
$Y(R_0)\subset R_0$. As $Y$ commutes with permutations, independence
of the automorphisms gives $Y(c_\sigma)=0$ for every $\sigma$.

We first bound the denominators. In a second set of indeterminates write
\[
 D_\sigma(y;x)=\prod_{i<j}(y_i-x_{\sigma(j)})
             =\sum_\alpha a_\alpha(x)y^\alpha .
\]
At $y_i=x_{\tau(i)}$ its value is $\sigma\delta$ for $\tau=\sigma$.
Otherwise $\sigma^{-1}\tau(i)>i$ for some $i$, and the corresponding
factor is zero. Consequently
\begin{equation}\label{eq:simplepoles}
   (\sigma\delta)c_\sigma=\sum_\alpha a_\alpha(x)u(x^\alpha)\in\Q .
\end{equation}
The coefficients $a_\alpha(x)$ here are external to the application
of $u$. This step uses only that $u$ maps polynomials to polynomials.

Fix $c=c_\sigma\ne0$ and expand at $z=x_r=\infty$ over
$\C(x_1,\ldots,x_{r-1})$. For $i<r$ the polynomial $F(x_i)$ has
degree at most one in $z$. Integrating \eqref{eq:field} twice with
respect to the auxiliary variable gives
\begin{align*}
 F(z)&=(-1)^{r+1}\int_0^z (z-t)^2\prod_{i<r}(t-x_i)\,dt\\
     &=\frac{2(-1)^{r+1}}{r(r+1)(r+2)}z^{r+2}+O(z^{r+1}).
\end{align*}
Here integration denotes polynomial antidifferentiation.
If $c=a z^n+O(z^{n-1})$ with $a\ne0$ and $n\ne0$, then
$F(z)\pp_z c$ has leading exponent $n+r+1$. The other terms in
$Y(c)$ have exponents at most $n+1$. This contradicts $Y(c)=0$.
Thus $n=0$. Now the other terms have degree at most one, so
$\pp_z c=O(z^{-r-1})$ and $c=a+O(z^{-r})$.
By \eqref{eq:simplepoles}, $\delta(c-a)$ is a polynomial in $z$ over
the coefficient field. Since $\deg_z\delta=r-1$, this polynomial is
$O(z^{-1})$ and hence zero. Repeating the argument with each variable
in place of $x_r$ gives $c\in\C$.
\end{proof}

\begin{lemma}\label{lem:variation}
On a polynomial ring with finite-dimensional graded pieces suppose
$A_i(\eps)=M_{f_i}+\eps X_i+O(\eps^2)$ are polynomial families of positive
degree shifts $a_i$, with $X_i$ derivations. For a weighted homogeneous
relation $N(f_1,\ldots,f_l)=0$ choose an ordering of every monomial.
Then $B(\eps)=N(A(\eps))/\eps$ is polynomial and
\[
 B(0)=M_b+\sum_i M_{(\pp_i N)(f)} X_i,\qquad b=B(0)1 .
\]
A graded operator commuting with the $A_i(\eps)$ through degree $k$
for a fixed $\eps\ne0$ commutes with $B(\eps)$ in the same range.
The generic dimension of this solution space is bounded above by the
nullity at zero with the equation for $B(0)$ included.
\end{lemma}
\begin{proof}
The relation kills the constant term. Each term linear in $\eps$
contains one derivation. Differentiating a multiplier to its right
contributes to $M_b$, while differentiating the argument gives the
displayed sum, independently of the ordering. Since every shift is
positive, each intermediate degree lies between the initial and final
degrees. The nullity bound follows by adjoining the commutation equation
for $B(\eps)$ to the finite system and specializing its minors.
\end{proof}

\begin{theorem}\label{thm:sharp}
Fix $r\ge3$. For a general common weight $\D$ one has
\begin{equation}\label{eq:penultimate}
 \dim E_{\cb+r}=r!-1+h_{\cb},\qquad
 K_r(\D)=\cb+r+1=\binom{r+1}{2}+1 .
\end{equation}
\end{theorem}
\begin{proof}
We treat the last two orders by the same specialization.
Put $\eps=\D^{-1}$ and, for $1\le m\le r+1$, let
\[
 A_m(\eps)=M_{p_m}+\frac{\eps}{m+1}\sum_i x_i^{m+1}\pp_{x_i}.
\]
For $\eps\ne0$ this is $\eps V_m/(m+1)$ at weight $\eps^{-1}$.
Consider the polynomial of weighted degree $r+1$
\[
 N(u_1,\ldots,u_{r+1})=
 [v^{r+1}]\exp\left(\sum_{m=1}^{r+1}(-1)^{m-1}u_m v^m/m\right),
 \qquad \deg u_m=m .
\]
Since the series at $u_m=p_m$ agrees through degree $r+1$ with
$\prod_i(1+x_i v)$, we have $N(p)=0$. Order the factors in each
monomial by increasing index and use this order to define
\begin{equation}\label{eq:augmented}
 B(\eps)=\eps^{-1}N\big(A_1(\eps),\ldots,A_{r+1}(\eps)\big).
\end{equation}
By Lemma~\ref{lem:variation} this is polynomial of shift $r+1$.

For $k\ge\cb$ let $M_k(\eps)$ be the matrix of the commutation equations
for a graded map through degree $k$ with $V_{-1}$, all $A_m(\eps)$ and
$B(\eps)$, whenever both endpoints lie in this range.
For $\eps\ne0$ every jet endomorphism satisfies these equations by
Lemma~\ref{lem:window} and Lemma~\ref{lem:variation}. Thus
\[
 \dim_{\C(\D)} E_k^{\rm gen}
 \le \dim_{\C(\eps)}\ker M_k(\eps)
 \le \dim_\C\ker M_k(0),
\]
where $E_k^{\rm gen}$ is obtained over $\C(\D)$ and the second
inequality follows by specialization of minors.
The derivation in Lemma~\ref{lem:variation} is obtained from
$\pp_{u_m}N(p)=(-1)^{m-1}e_{r+1-m}/m$. This gives
\begin{equation}\label{eq:firstvariation}
 B(0)=Y+M_b,\qquad
 Y=\sum_i F(x_i)\pp_{x_i},\qquad
 F(t)=\sum_{m=1}^{r+1}\frac{(-1)^{m-1}e_{r+1-m}}{m(m+1)}t^{m+1}.
\end{equation}
Here $b=B(0)1$ is symmetric, and differentiating $F$ twice gives
\eqref{eq:field}.

A solution at zero commutes in the given range with multiplication by
$p_1,\ldots,p_r$, hence by every homogeneous element of $R_0$ whose
product stays in range. Its values on the basis of
Lemma~\ref{lem:artin} therefore extend uniquely to a graded $R_0$-linear
map $u$ on $\Q$ agreeing with the solution through degree $k$.
Subtracting $M_b$ gives
\[
 [u,Y]\Q_j=0\quad(j\le k-r-1),\qquad
 [u,Y](aq)=a[u,Y](q)\quad(a\in R_0),
\]
the latter because $Y(a)\in R_0$.

For $k=\cb+r+1$ every basis vector satisfies this test, so
$[u,Y]=0$ on $\Q$. Theorem~\ref{lem:rigidfield} bounds the nullity
at zero by $r!$. The faithful permutation action gives equality
for general $\D$. For the same $\D$, after excluding the finite
exceptional set of Corollary~\ref{cor:general}, all subsequent
restrictions are injective by \eqref{eq:kernel}. The permutations
remain independent. Theorem~\ref{thm:gap} supplies the matching
lower bound on $K_r$.

Now take $k=\cb+r$ and let $P_{-}$ be the alternating projector.
The unique top monomial $m=\prod_i x_i^{i-1}$ in the basis of
Lemma~\ref{lem:artin} has $P_{-}m=\pm\delta/r!$. All lower
basis vectors have zero alternating projection. Hence we may replace
$m$ by $\delta$ in that basis. Since $P_{-}$ commutes with $Y$,
the $R_0$-linear map $[u(1-P_{-}),Y]$ vanishes on the lower vectors
and on $\delta$. Theorem~\ref{lem:rigidfield} now puts $u(1-P_{-})$
in $\C[S_r](1-P_{-})$, of dimension $r!-1$. The map $uP_{-}$
is determined by $u\delta$ since $P_{-}\Q=R_0\delta$. Moreover
$V_{-1}u\delta=uV_{-1}\delta=0$, giving at most $h_{\cb}$ further
parameters. This upper bound agrees with \eqref{eq:signlow}.
\end{proof}

\begin{corollary}\label{cor:radical}
For $r\ge3$ and general $\D$, let $e$ be the sign projector. Set $H_{\cb}=\ker(V_{-1}|_{\Q_{\cb}})$
and $H_{\cb}'=(1-e)H_{\cb}$. On the jet side
\[
 \mathscr E_{\cb+r}\simeq
 \begin{pmatrix}\C&0\\ H_{\cb}'&\C[S_r](1-e)\end{pmatrix}.
\]
Its Jacobson radical is the lower left block, of square zero and
dimension $h_{\cb}-1$. On the conformal side take the opposite algebra.
\end{corollary}
\begin{proof}
Denote the map in the proof of Theorem~\ref{thm:gap} by $T_v$,
$v\in H_{\cb}$. It vanishes on the nonalternating source and takes
$\delta$ to $v$. Since $\sigma$ commutes with every mode and
$eH_{\cb}=\C\delta$, we have
\[
 \sigma T_v=T_{\sigma v},\qquad T_v\sigma=\operatorname{sgn}(\sigma)T_v,
 \qquad T_vT_w=\alpha(w)T_v\quad(ew=\alpha(w)\delta).
\]
In particular $T_\delta=e$. Theorem~\ref{thm:sharp} shows that
the group algebra and the $T_v$ exhaust the centralizer by dimension.
The maps for $v\in H_{\cb}'$ form a square-zero ideal with semisimple
quotient $\C[S_r]$, proving both assertions.
\end{proof}

\subsection{Source types before stabilization}
\begin{proposition}\label{prop:early}
For general common weight and $r\ge3$, put $k=\cb+r-j$, $0\le j\le r$,
and $A_k=\mathscr E_k$. If $e_\gamma$ is the central projector of
type $\gamma$ in the group algebra, then
\begin{equation}\label{eq:source}
 A_k e_\gamma=\C[S_r]e_\gamma\qquad\text{whenever } b(\gamma')>j.
\end{equation}
Moreover, with $e$ and $H_{\cb}'$ as in Corollary~\ref{cor:radical},
$B_k=(1-e)A_k(1-e)$ and $R_k=\radc B_k$, one has
\[
 A_k=\begin{pmatrix}\C&0\\ H_{\cb}'& B_k\end{pmatrix},
 \qquad (\radc A_k)^a=
 \begin{pmatrix}0&0\\ R_k^{a-1}H_{\cb}'& R_k^a\end{pmatrix}\quad(a\ge1).
\]
\end{proposition}
\begin{proof}
Impose the additional linear equations $u=u e_\gamma$ before the
specialization in Theorem~\ref{thm:sharp}. Choose the equivariant
basis space $\mathcal U$ of Section~\ref{sec:sing}. In type $\gamma$ its
largest degree is $\cb-b(\gamma')\le k-r-1$ by \eqref{eq:fake}.
Consequently $[u,Y]$ vanishes there, and also on all remaining types
since $Y$ commutes with $e_\gamma$. By $R_0$-linearity it vanishes
everywhere. Theorem~\ref{lem:rigidfield} bounds the specialized
dimension by $\dim\C[S_r]e_\gamma$, attained by faithfulness.

The nonalternating source is generated below $\cb$, by the bound on
multiplicities in Theorem~\ref{thm:harmonic} and the unique sign
type at the top of $\coinv_r$. Thus it cannot map into the alternating
part, whose first degree is $\cb$. On the latter the ordered words
of Lemma~\ref{lem:signfree} still give a basis in the window. The
maps $T_v$ of Corollary~\ref{cor:radical} therefore give the entire
first column. The radical formula follows by multiplying triangular
matrices, since the quotient by the stated ideal at $a=1$ is semisimple
and the ideal is nilpotent.
\end{proof}
In particular, two orders before stabilization only the sign and the
sign twist of the standard representation can supply extra maps.

\section{Exceptional weights and the first stable order}\label{sec:exception}
For $r\ge3$ let $\mathcal X_r=\{\D\ne0:K_r(\D)>\cb+r+1\}$.
It is finite by Theorem~\ref{thm:sharp}. Define the monic reduced
exceptional polynomial $P_r(T)=\prod_{\alpha\in\mathcal X_r}(T-\alpha)$.
For each $\cb+r+1\le k\le\bnd_r$, take the monic gcd of the minors
of generic rank in the matrix of Lemma~\ref{lem:window}. Multiply
these gcds, take the square-free part and remove $T$ if present.
The result is $P_r$, since the permutation action is faithful in
this range and the generic nullity is $r!$.
By Theorems~\ref{main:A} and~\ref{main:B} all higher orders have
dimension $r!$ at every nonzero weight. The matrices can be written
over $\mathbb Q[T]$, so $P_r\in\mathbb Q[T]$.

\begin{example}\label{ex:three}
For $r=3$ and general $\D$ the dimensions of $E_k$ at orders zero
through seven are
\[
 1,\quad 5,\quad 11,\quad 15,\quad 15,\quad 9,\quad 9,\quad 6.
\]
The first three follow from $E_0=\C$ and Propositions~\ref{thm:first}
and~\ref{thm:second}. To compute the other entries, put
\[
 s=\tfrac13\sum_i x_i,\quad y_i=x_i-s,\quad q=\sum_i y_i^2,
 \quad w=\sum_i y_i^3,\quad t_i=y_i^2-q/3 .
\]
Then $R_0=\C[s,q,w]$, and an $R_0$-basis of $\Q$ is
$1,y_1,y_2,t_1,t_2,\delta$. Indeed modulo $(s,q,w)$ the two linear
forms are independent and eliminating $y_3$ leaves the single quadratic relation
\mbox{$y_1^2+y_1y_2+y_2^2=0$}. The class of $\delta$ is nonzero
by alternating projection. The graded dimensions from
Lemma~\ref{lem:artin} give the assertion by graded Nakayama and freeness.

For $k\ge3$ the images of these basis vectors under a solution at
$\eps=0$ are translation invariant, by commutation with $V_{-1}$.
This gives the upper bound $1+2\cdot2+2\cdot3+4=15$.
Compute the quiver over $\C(\D)$. By specialization of the minors in
Lemma~\ref{lem:window}, the dimensions agree with these generic values
outside a finite set. Through order three, Theorem~\ref{thm:path}
gives at most $3+4(1+2)=15$ equations on $1+4+9+16=30$ unknowns.
The upper bound is therefore attained.
At order four the joint map
$\hwt_4\to\hwt_0\oplus\hwt_1\oplus\hwt_2$ of outgoing arrows is
injective by Corollary~\ref{cor:general}. Its cokernel is a trivial
line by \eqref{eq:hook}. The invariant functionals on the target
are spanned by projection to $\hwt_0$ and $B_{02}$ on $\hwt_2$.
Indeed $B_{02}\ne0$, since otherwise $\dim E_2=1+4+9$.
Both functionals transform by the scalar on $\hwt_0$ under any
endomorphism through order three, by \eqref{eq:quiver}. Thus the
image hyperplane is preserved, and each endomorphism extends uniquely.

At order five we may test $[u,Y]y_i=0$. By \eqref{eq:field},
$F''(s+t)=-t^3+qt/2+w/3$, whence
\[
 F(s+t)=F(s)+F'(s)t+wt^2/6+qt^3/12-t^5/20 .
\]
Substitute $t=y_i$, use $y_i^3=qy_i/2+w/3$, and subtract the mean
over the three indices to obtain
\[
 Y(y_i)=\left(F'(s)+\frac{7q^2}{240}\right)y_i+\frac{3w}{20}t_i.
\]
If $u(y_i)=\sum_{j=1}^2 a_{ij}y_j$ for $i=1,2$, commutation and
cancellation of $w$ give $u(t_i)=\sum_{j=1}^2 a_{ij}t_j$.
Thus at most $1+4+4=9$ parameters remain, attaining the lower bound
of Theorem~\ref{thm:gap}. The last two entries follow from
Theorem~\ref{thm:sharp}.
\end{example}

\subsection{Two factors at every common weight}
\begin{theorem}\label{thm:twoexact}
For two factors one has
\[
 K_2(\D)=
 \begin{cases}
 \infty,&\D=0,\\
 4,&\D=-1/2,\\
 5,&\D=-2/3,\\
 1,&\text{otherwise}.
 \end{cases}
\]
For $\D\ne0$ one has $\tau_2(\D,\D)=K_2(\D)$.
For $\D=0$ one has $\tau_2(0,0)=3$ and
$\dim\mathscr E_\infty(0,0)=5$.
\end{theorem}
\begin{proof}
Write $D=2\D$, $X=z_1+z_2$ and $y=z_1-z_2$. Formula~\eqref{eq:polynomial}
gives
\begin{equation}\label{eq:twoaction}
 L_\la y^j=(X+D\la)\sum_{l\ {\rm even}}\binom jl\la^l y^{j-l}
             +\sum_{l\ {\rm odd}}\binom jl\la^l y^{j-l+1}.
\end{equation}
In particular every term below relative degree $j$ has the same
parity in $y$ as $j$. For $u$ homogeneous of degree $j$ put
$R_j(u)=L_\la u-(X+(D+j)\la)u$. A singular vector has $R_j(u)=0$.
By Theorem~\ref{thm:degree} only $j\le3$ can occur.

First suppose $D\ne0$. At degree two,
\[
 R_2(ay^2+bX^2)=\big(a+(1+2D)b\big)X\la^2+D(a+b)\la^3,\qquad
 R_2(Xy)=(D+1)y\la^2 .
\]
Thus only $D=-1$ gives a singular line, spanned by $Xy$.
In degree three the even part $aXy^2+bX^3$ gives coefficients
$D(a+b)$ and $(D+1)a+(1+3D)b$ at $\la^4$ and $X\la^3$,
respectively, forcing $a=b=0$. The odd part satisfies
\[
 R_3(ay^3+bX^2y)=\big(3a+(3+2D)b\big)Xy\la^2+
                \big((3D+1)a+(D+1)b\big)y\la^3.
\]
The determinant is $-2D(3D+4)$. At $D=-4/3$ the singular line is
spanned by $y^3-9X^2y$, the symbol of Grozman's third-order operator
up to scale \cite{Gro}.

At order one the two permutations span $E_1$ by
Proposition~\ref{thm:first}. Since $h_j=1$, equation~\eqref{eq:kernel}
leaves just one additional map at each of the two exceptional
parameters, first appearing at the corresponding singular degree $j$. It sends
$y^j$ to the indicated singular vector and the lower generators
to zero. By parity in \eqref{eq:twoaction}, sending $y^{j+1}$ to
zero extends the map through order $j+1$. At order $j+2$ it suffices
to consider extensions with odd image, since projection onto the odd
powers of $y$ commutes with the action and fixes the given image.

For $D=-1$ write the odd image of $y^4$ as $aX^3y+bXy^3$.
The required identity is
$R_4(aX^3y+bXy^3)=6X^2y\la^2-2Xy\la^3$.
The coefficient of $y^3\la^2$ gives $2b=0$. The other two displayed
terms then require $3a=6$ and $a=-2$, a contradiction.

For $D=-4/3$ the odd image $v=ay^5+bX^2y^3+cX^4y$ must satisfy
\[
 R_5(v)=\left(10X\la^2-\tfrac{10}{3}\la^3\right)(y^3-9X^2y).
\]
The coefficients of $Xy^3\la^2$ and $y^3\la^3$ yield
$30a+13b=30$ and $-10a+5b=-10$, hence $a=1$, $b=0$.
Comparing $X^3y\la^2$ and $X^2y\la^3$ now requires
$14c/3=-90$ and $2c=30$, again impossible.
All later restrictions are injective and both permutations always lift.
Theorem~\ref{main:B} identifies the full algebra for $\D\ne0$,
proving both order assertions in this case.

Finally let $D=0$. In degrees zero to three the singular dimensions
are $1,2,1,1$. The last two lines are spanned by $y^2-X^2$ and
$y^3-X^2y$. Indeed in degree three the even part above has
$2a=0$ from $y^2\la^2$ and then $3b=0$ from $X^2\la^2$.
Thus \eqref{eq:kernel} gives $\dim E_2\le4$ and $\dim E_k\le5$
for $k\ge3$. Theorem~\ref{thm:chambers} gives full dimension five.
By Theorem~\ref{main:A} and injectivity above $\beta_2=3$ all
orders from three on therefore recover the full algebra.
\end{proof}

\subsection{Three factors at every common weight}
\begin{theorem}\label{thm:threeexact}
For $d=\D$ put $L=4d+5$, $M=2d+3$ and $P=6d^3+4d^2-2d-1$.
The first stable order for the permutation algebra is
\[
 K_3(d)=
 \begin{cases}
 \infty,&d=0,\\
 8,&LMP=0,\\
 7,&\text{otherwise}.
 \end{cases}
\]
For $d\ne0$ one has $\tau_3(d,d,d)=K_3(d)$, while
$\tau_3(0,0,0)=10$.
\end{theorem}
\begin{proof}
Theorem~\ref{thm:gap} gives $K_3(d)\ge7$, and
Proposition~\ref{prop:tower} gives injectivity of restriction from
order $j$ to $j-1$ for $j>\beta_3=7$. Thus for nonzero weights
we need only test orders seven and eight, provided the latter
has dimension six.

Use $s,y_i,q,w,t_i$ and the basis of Example~\ref{ex:three}.
Over $R_0=\C[s,q,w]$ decompose $\Q$ into the four free summands
\[
 A=R_0,\qquad B=R_0\delta,\qquad
 C_j=R_0y_j\oplus R_0t_j\quad(j=1,2).
\]
On the relative polynomials in the $y_j$ let $R$ be the derivation
$Ry_j=t_j$. The identities $\sum y_j=0$ and $y_j^3=qy_j/2+w/3$ give
\[
 Rq=2w,\quad Rw=q^2/2,\quad R\delta=0,\quad Rt_j=qy_j/3.
\]
The identity for $\delta$ follows by summing the factors $y_i+y_j$
in $R(y_i-y_j)=(y_i+y_j)(y_i-y_j)$ over $i<j$. For a relative form $p$
of degree $i$, expansion of \eqref{eq:density} gives
\begin{align*}
 V_1(s^ap)&=(a+2i+6d)s^{a+1}p+s^aRp+\tfrac a3 qs^{a-1}p,\\
 V_2(s^ap)&=(a+3i+9d)s^{a+2}p+3s^{a+1}Rp\\
           &\quad +(a+i/2+3d)qs^ap+\tfrac a3 ws^{a-1}p .
\end{align*}
Terms with negative exponents are omitted. In particular the vector
field part of $V_2$ sends $y_j$ to $3s^2y_j+3st_j+qy_j/2$.
Since $V_{-1}=\pp_s$ and $V_0$ acts by degree plus $3d$, the
four summands are submodules and $C_1\simeq C_2$. Write $C$ for
one copy. We compute all nine ordered blocks $X\to Y$ for
$X,Y\in\{A,B,C\}$, including maps between distinct types.

In the degree window of Lemma~\ref{lem:window}, commutation with
$V_0,V_{-1}$ is equivalent to
\[
 U(s^ap)=\sum_{l=0}^a\binom al s^{a-l}U_l(p),\qquad
 U_l(p)=U(s^lp)|_{s=0}\in Y_{i+l}\cap\ker\pp_s .
\]
This is Taylor's formula. Use the relative monomials $q^u w^v e$
with $e$ one of the indicated free generators. For each source
monomial $p$ and target monomial $z$ with $i=\deg p\le\deg z\le k$,
take one column for the coefficient of $z$ in $U_{\deg z-i}(p)$.
For $m=1,2$ and $a\ge0$ with $i+a+m\le k$, take the coefficients of
\[
                 6(UV_m-V_mU)(s^ap)\big|_{s=0}
\]
as rows over $\mathbb Z[d]$, discarding zero rows. These equations
suffice. By $[\pp_s,V_m]=(m+1)V_{m-1}$, once $U$ commutes with
$V_{m-1}$, the $s$-derivative of the commutator on $s^ap$ is its
value on $a s^{a-1}p$. Induction on $a$ gives vanishing for $m=1$,
then for $m=2$. Brackets generate the higher positive modes without
leaving the degree window.

The script \texttt{Jets\_Three\_Factors\_Check.py} uses the following reduction. Order the monomials by
$(\deg,u,v,e)$, columns by $(z,p)$ and rows by $(m,p,a,z)$. In the
rightmost nonzero column choose a nonzero entry $f$ of least degree, breaking
ties by fewest nonzero entries in the row, then least absolute leading
coefficient, then row order. For each other entry $g\ne0$ in this
column pseudo-divide $cg=hf+b$, where
$c=\operatorname{lc}(f)^{\deg g-\deg f+1}$ and $\deg b<\deg f$ or $b=0$.
Multiply its row by $c$, subtract $h$ times the pivot row and remove
the integer content. If any remainder is nonzero, append the pivot
row and repeat. Otherwise set the pivot row aside. These operations
preserve rank at every specialization, since all row scalings are by
nonzero constants. The zeros of the pivot products give a finite set
of possible rank drops.

Suppose $d\ne0$. The summand $A$ is generated by $1$ in every
degree window. Indeed $V_m1=(m+1)d p_m$ and the derivation part sends
$p_i$ to $i p_{i+m}$, so induction on the number of power sums gives
every product within the window. For source $C$ at order six the
systems with targets $A,B,C$ have sizes $41\times35,23\times19,
54\times48$, generic nullities $0,0,1$ and pivot products
$d^3,d^2,d^6(3d+2)$. Write $X[j]$ for the degree-$j$ part of $X$. In degree seven the transpose of the incoming
map $(V_1,V_2):C[6]\oplus C[5]\to C[7]$ has size $16\times12$ and
twelve constant pivots. Thus restriction is injective on these
blocks. At $d=-2/3$ the order-seven $C\to C$ matrix has rank
$83$ on $84$ columns by integer elimination. Consequently only
the alternating source can contribute extra maps.

For $B\to Y$ in order seven let $x$ be the single coefficient of
$U_0(\delta)$ and $v$ the coefficient vector of $U_3(\delta)$.
Eliminating the constant pivots gives
\[
\begin{array}{c|ccc}
Y&A&B&C\\ \hline
\text{size}&14\times14&10\times10&27\times25\\
\text{constant pivots}&11&8&22\\
\text{remaining columns (from zero)}&(0,4,7)&(0,3)&(0,7,10)\\
F_Y&MP&0&M
\end{array}
\qquad
\begin{aligned}
 dF_Y x&=0,\\ dL v+g_Y(d)x&=0 .
\end{aligned}
\]
Here $g_Y$ is a polynomial vector and $g_B=0$. For $Y=A,C$ take $aL+bF_Y=1$.
Replacing $v$ by $v+a g_Y x/d$ gives the equivalent diagonal systems
\[
 \operatorname{diag}(MP,L,L),\qquad
 \operatorname{diag}(0,L),\qquad
 \operatorname{diag}(M,L,L).
\]
The original $B\to A$ determinant is $\pm17496\cdot6^{14}d^3L^2MP$.
At $L=0$ the extra maps kill $\delta$, and generation fails in
degree six. Indeed, the incoming map $B[5]\oplus B[4]\to B[6]$ in the bases
$(s^2\delta,q\delta;s\delta)$ and $(s^3\delta,sq\delta,w\delta)$ has
determinant $-6dL$. At $M P=0$ every extra map from $B$ is determined
by its value on $\delta$.

Since $P$ has discriminant $404$ and is coprime to $dLM$, weighting
the block nullities on both sides by $(1,1,2)$ gives dimensions
$7,13,9$ at the roots of $P,L,M$ respectively and $6$ elsewhere
for $d\ne0$. In order eight only source $B$ needs checking by
injectivity. The three systems have sizes $28\times24,17\times15,
48\times40$, generic nullities $0,1,0$ and pivot products $d^2,d,d^3$.
Thus the dimension is six for every nonzero weight. Faithfulness and
injectivity above order seven prove the formula for $K_3(d)$,
and Theorem~\ref{main:B} gives $\tau_3(d,d,d)$.

At zero, use integer elimination on the original equations. In the
order $A,B,C$ the nullity matrices at orders nine and ten are
\[
 \begin{pmatrix}3&1&3\\2&2&3\\2&2&6\end{pmatrix},
 \qquad\begin{pmatrix}3&1&3\\1&2&2\\2&2&6\end{pmatrix}.
\]
Weighting both sides by $(1,1,2)$ at each order gives the dimensions
\[
 1,\ 7,\ 16,\ 32,\ 42,\ 54,\ 58,\ 58,\ 52,\ 52,\ 49
 \qquad (0\le k\le10).
\]
By Theorems~\ref{thm:chambers} and~\ref{main:A} the eventual
dimension is $49$. All restrictions above order ten are therefore
isomorphisms by injectivity, and the full algebra maps isomorphically
to order ten. Order nine still has dimension $52$, proving
$\tau_3(0,0,0)=10$ and $K_3(0)=\infty$.
\end{proof}

\begin{corollary}\label{cor:threeblock}
At the nonzero exceptional weights the radical of $\mathscr E_7(d,d,d)$
is square-zero, of dimension $1,3,6$ according as $P,M,L$ vanishes
in the notation of Theorem~\ref{thm:threeexact}. The semisimple
quotient is $\C[S_3]$ in the first two cases and $\C[S_3]\times\C$
in the last.
\end{corollary}
\begin{proof}
Grouping the two copies of $C$ together, the only off-diagonal
blocks are from $B$ to $A$ and $C^{\oplus2}$. They form a square-zero ideal of the stated dimension.
The diagonal algebra is semisimple unless possibly $d=-5/4$.
There the additional endomorphism $h$ of $B$ with $h(\delta)=0$
vanishes through degree five, since $V_1\delta=-3s\delta/2$
and $V_1(s\delta),V_2\delta$ have determinant $15/8$ in the basis
$(s^2\delta,q\delta)$. Normalize $h$ by $h(s^3\delta)|_{s=0}=w\delta$, so
$h(s^3\delta)=w\delta$. Applying $h$ to
$V_1(s^2\delta)=(s^3/2+2sq/3)\delta$ and
$V_1(q\delta)=(5sq/2+2w)\delta$ gives $h(w\delta)=15w\delta/16$.
Thus $h^2=15h/16$ by the two determining coefficients above, and
the $B$ block is $\C\times\C$.
\end{proof}

This proves Theorem~\ref{main:E}. The exceptional polynomial is
\[
 P_3(T)=\tfrac1{48}(4T+5)(2T+3)(6T^3+4T^2-2T-1).
\]
Since the cubic factor has no rational root, irrational exceptional
weights already occur for three factors.

\section{Polynomial intertwiners and their tensor product}\label{sec:intertwine}
For a Lie conformal algebra $R$, the filtration of the ordinary
tensor product in Section~\ref{sec:finite} has inclusions
$F_k\subseteq F_{k+1}$. A bound on the degree of polynomial
intertwiners gives an inverse system. Its transition maps discard
the coefficients of highest degree.

\subsection{The coefficient module at a fixed order}
Let $r\ge2$ and fix finite $R$-modules $M_i$ with frames $W_i$ as
in Definition~\ref{def:F}. In this section and the next,
$\bfla=(\la_1,\ldots,\la_r)$ denotes a tuple of formal variables.
For any target $Q$ put
\[
 Q\{\bfla\}=\frac{Q[\la_1,\ldots,\la_r]}
                   {(\pp_Q+\sum_i\la_i)Q[\la_1,\ldots,\la_r]} .
\]
Eliminating $\la_r$ identifies this space with $Q[\la_1,\ldots,\la_{r-1}]$.
The total degree filtration is independent of the variable eliminated
because each change of variables is affine with coefficients acting on $Q$.

\begin{definition}
A polynomial intertwiner is a multilinear map $I_{\bfla}:\prod_i M_i\to
Q\{\bfla\}$ satisfying
\begin{align}
 I_{\bfla}(\ldots,\pp u_i,\ldots)&=-\la_i I_{\bfla}(\uu),\label{eq:multi1}\\
 a_\mu I_{\bfla}(\uu)&=\sum_{i=1}^r
 I_{\bfla+\mu e_i}(u_1,\ldots,a_\mu u_i,\ldots,u_r) .\label{eq:multi2}
\end{align}
Here $e_i$ is the $i$th coordinate vector. Both sides of \eqref{eq:multi2}
are read modulo $\pp_Q+\sum_i\la_i+\mu$. The order is at most $k$ if the degree
on $\prod_i W_i$ is at most $k$. Denote the space of these maps by
$\cI_k(M_1,\ldots,M_r;Q)$, with frames understood.
\end{definition}

For two factors the convention gives $I_\la(\pp u,v)=-\la I_\la(u,v)$
and $I_\la(u,\pp v)=(\pp_Q+\la)I_\la(u,v)$.
The shift in \eqref{eq:multi2} ensures that a change of representative
on either side adds a multiple of $\pp_Q+\sum_i\la_i+\mu$.
Write $\cI(\mathbf M;Q)$ for the space of all polynomial intertwiners.
The order bounds the degrees on the given frames. The degrees on
arbitrary tuples need not be uniformly bounded.

\begin{lemma}\label{lem:torsion}
For $r\ge2$, every polynomial intertwiner factors through the quotient
of each input by its $H$-torsion. Its order on the image frames is unchanged.
\end{lemma}
\begin{proof}
If $p(\pp)u=0$ with $p\ne0$, then $p(\pp+\mu)a_\mu u=0$.
The highest coefficient in $\mu$ forces $a_\mu u=0$, so the torsion
is an $R$-submodule. In the intertwiner relation eliminate a variable
different from $\la_i$. A value with $u$ in slot $i$ is killed by
$p(-\la_i)$, which acts injectively on polynomials even if $Q$ has
torsion. Hence the value vanishes. The values on the image frames
are precisely those on the original frames.
\end{proof}

\begin{theorem}\label{thm:universal}
For arbitrary finite framed $R$-modules there is a finite $R$-module $\cJ_k$
and a natural isomorphism
\[
  \Hom_R(\cJ_k,Q)\ \simeq\ \cI_k(M_1,\ldots,M_r;Q)
\]
for every target $Q$. The bound in Proposition~\ref{prop:bound}
also bounds the number of $H$-generators of $\cJ_k$.
\end{theorem}
\begin{proof}
Fix a basis of each frame. Let $E$ be the free $H$-module on
symbols $w_{\vv,b}$ indexed by tuples of basis elements and multi-indices
$b\in\mathbb N^{r-1}$ with $|b|\le k$.
Each admissible $I$ has an $H$-linear coefficient map $q_I:E\to Q$ taking $w_{\vv,b}$
to the coefficient of $\la^b$ in $I_{\bfla}(\vv)$ after eliminating $\la_r$.

To define the action, choose linear lifts of $M_i$ to $H\ot W_i$ under the
multiplication maps. Expand $a_\mu v_i$ using these lifts. In the right side
of \eqref{eq:multi2} use \eqref{eq:multi1} and the formal polynomials
$\sum_b\la^b w_{\vv,b}$. Eliminate $\la_r$ by $-\pp_E-\mu-\sum_{i<r}\la_i$.
For $|b|\le k$ declare the resulting coefficient to be $B_a(\mu)w_{\vv,b}$
and extend by $B_a(\mu)f(\pp)=f(\pp+\mu)B_a(\mu)$. By construction,
\[
 q_I B_a(\mu)=a_\mu q_I .
\]

The image of each coefficient map is therefore a finite stable
submodule containing the coefficients of all values of the intertwiner.
To form $K=\bigcap_I\ker q_I$ it suffices to take targets in a small
skeleton of the finite modules. The displayed identity shows that
$K$ is stable. On $E/K$ the coefficient maps jointly separate points,
so the induced operators are independent of the lifts and satisfy the
module identities. Applying the same argument coefficientwise shows
that the universal polynomials respect the relations in each input,
that all terms of excess degree in \eqref{eq:multi2} vanish, and that
the identities hold on arbitrary tuples. We thus have an intertwiner
with target $\cJ_k=E/K$. Each $q_I$ descends to this quotient, and
its values on the universal coefficients determine it uniquely.
\end{proof}

\subsection{Independence of the frames}
Let $\fr$ be the category of finite $R$-modules, replaced when needed
by a small skeleton. Our convention for morphisms is
\[
 \Hom_{\Pro(\fr)}((U_i)_i,(V_j)_j)=
    \lim_j\colim_i\Hom_\fr(U_i,V_j).
\]
We identify each module with its constant inverse system.
For a single input we take the ordinary Hom functor, represented
by that input.

\begin{theorem}\label{thm:pro}
The inclusions of successive intertwiner spaces induce surjections
$\cJ_{k+1}\twoheadrightarrow\cJ_k$. Their inverse system $\cJ(\mathbf M)$
is natural in all inputs and independent of the frames up to canonical
isomorphism. For finite $Q$ it satisfies
\[
 \Hom_{\Pro(\fr)}(\cJ(\mathbf M),Q)
 \simeq \cI(\mathbf M;Q),
\]
where the right side consists of all polynomial intertwiners.
\end{theorem}
\begin{proof}
The identity of the representing module corresponds to the universal
intertwiner. At order $k$ this intertwiner also satisfies the bound
$k+1$. The induced transition map kills the coefficients of degree
$k+1$ and preserves those of lower degree, which generate $\cJ_k$.
Since the frames have finite bases, the values of any intertwiner on
tuples of basis elements have bounded degree. Taking the direct
limit thus gives all polynomial intertwiners.

If $W_i'\subseteq\sum_{j\le b_i}\pp^j W_i$, sesquilinearity raises
the bound by at most $\sum_i b_i$. The reverse change also has a finite
bound. The composites are transition maps, so these comparisons are
inverse pro-morphisms. Applying the estimate to images of frames gives
naturality under arbitrary morphisms.
\end{proof}

\begin{proposition}\label{prop:single}
For $r\ge2$ the following conditions are equivalent.
\begin{enumerate}
\item There is a universal polynomial operation to an $R$-module $U$
through which every polynomial operation to a finite target factors
uniquely.
\item The orders of operations into all finite targets are uniformly
bounded on one choice of frames.
\item The maps $\cJ_{k+1}\to\cJ_k$ are isomorphisms for all sufficiently
large $k$.
\end{enumerate}
When these conditions hold, a finite module represents the functor on
all targets.
\end{proposition}
\begin{proof}
The universal operation in (1) has finite degree on the frame tuples.
Postcomposition preserves this bound, giving (2). If $h$ is a bound
in (2), then every operation into an arbitrary target also has
order at most $h$ by the finite coefficient submodule in the proof
of Theorem~\ref{thm:universal}. Hence for $k\ge h$ the two adjacent
objects represent the same functor and the transition is its canonical
isomorphism. Under (3), the direct limit in Theorem~\ref{thm:pro}
is represented by any term past stabilization, giving (1).
\end{proof}

\subsection{Substitution and associativity}\label{sec:comp}
Consider a block of $m\ge2$ inputs $\mathbf M$ followed by $n\ge1$
inputs $\mathbf N$. Denote their variables by $\boldsymbol\lambda$
and $\boldsymbol\tau$, respectively, and put $s=\sum_{i=1}^m\la_i$.
Use the coefficients of the inner universal polynomial as the frame of
$\cJ_k(\mathbf M)$. For the outer operation the first variable is $s$.
If the inner operation has order $k$ and the outer one has order $l$ on
this frame, substitution has order at most $k+l$. Indeed eliminate
$\la_m$ in the inner polynomial. A translation on an inner coefficient
becomes $-s$ in the outer operation. After eliminating $\tau_n$, substitution
of $s=\sum_i\la_i$ does not increase total degree. More explicitly,
if the inner value is $\sum_\alpha\la_{<m}^\alpha w_\alpha$ in these
coordinates and the outer operation is $J$, the composite is
\[
 \sum_\alpha \la_{<m}^\alpha J_{s,\boldsymbol\tau}
                   (w_\alpha,\mathbf v)\big|_{s=\sum_i\la_i}.
\]
Substitution respects the inner relation $\pp+\sum_i\la_i=0$.
In \eqref{eq:multi2} for the outer operation the first parameter
of the term acting on the inner value is $s+\mu$, the sum of
the parameters in each shifted inner tuple. The inner identity
then gives the intertwiner identity for the composite. By universality
we obtain maps
\begin{equation}\label{eq:compose}
 \cJ_{k+l}(\mathbf M,\mathbf N)
       \longrightarrow \cJ_l(\cJ_k(\mathbf M),\mathbf N).
\end{equation}

\begin{lemma}\label{lem:curry}
Every order-$h$ operation on $(\mathbf M,\mathbf N)$ factors through
the universal operation on $\cJ_h(\mathbf M)$ and a unique outer operation
of order at most $h$ on its coefficient frame and the frames of $\mathbf N$.
\end{lemma}
\begin{proof}
For any target $Q$ form the vector space $G$ of multilinear maps
\[
 g_{s,\boldsymbol\tau}(\mathbf v)\in
 Q[s,\boldsymbol\tau]/(\pp_Q+s+\textstyle\sum_j\tau_j)
\]
with $g(\ldots,\pp v_j,\ldots)=-\tau_j g(\mathbf v)$. No equivariance
is imposed on these maps. Put $\pp_G g=-sg$ and set
\begin{equation}\label{eq:curry}
 (a_\mu g)_{s,\boldsymbol\tau}(\mathbf v)=
 a_\mu g_{s-\mu,\boldsymbol\tau}(\mathbf v)
 -\sum_j g_{s-\mu,\boldsymbol\tau+\mu e_j}
        (v_1,\ldots,a_\mu v_j,\ldots,v_n).
\end{equation}
The first term is well defined because moving $a_\mu$ past $\pp_Q$
adds $\mu$, and in each other term the two shifts cancel. In the shifted
slot $(\pp+\mu)a_\mu v_j$ evaluates to $-\tau_j a_\mu v_j$.
The right side is polynomial in $\mu$ on each tuple of generators
of $\mathbf N$. Sesquilinearity extends the common degree bound on
these finitely many tuples to all inputs, so the formula takes
values in $G[\mu]$.
To check Jacobi, expand the commutator before imposing the translation
rules. The actions on the output commute with precomposition in
each input, and terms involving distinct inputs cancel. The two
output terms give the bracket on $Q$, while precomposition twice
in one slot gives the negative of the bracket on $N_j$. The common
argument is $s-\mu-\nu$, as required. Multiplication by $-(s-\mu)$
in \eqref{eq:curry} gives the translation law. Thus $G$ is a conformal
module, possibly infinite over $H$.

In the given operation change coordinates from $\la_m$ to
$s-\sum_{i<m}\la_i$ and eliminate $\tau_n$. Read it as a polynomial
in $\la_1,\ldots,\la_{m-1}$ with coefficients in $G$. This is possible
because the inputs $\mathbf N$ have finite frames and multiplying by
$-\tau_n=\pp_Q+s+\sum_{j<n}\tau_j$ introduces no internal variables.
In the shifted identity put $s=\sum_{i=1}^m\la_i+\mu$, so that
$s-\mu$ is the original block sum. Moving the external terms of
\eqref{eq:multi2} to the left gives the intertwiner identity into
$G$ by \eqref{eq:curry}. For inner inputs in their frames the
internal degree is at most $h$ on external generators and hence
on all external inputs. Theorem~\ref{thm:universal} therefore gives
a map $\cJ_h(\mathbf M)\to G$. Evaluation gives the outer intertwiner.
Its values on the coefficient frame are the coefficients of the
original polynomial in the new coordinates. They have degree at most
$h$ in $(s,\tau_1,\ldots,\tau_{n-1})$ and determine the outer
intertwiner uniquely.
\end{proof}

For inverse systems of inputs $\mathbf U^a=(U_i^a)_i$ use the functor
on finite targets
\begin{equation}\label{eq:proinputs}
 Q\longmapsto\colim_{i_1,\ldots,i_r}
       \cI(U^1_{i_1},\ldots,U^r_{i_r};Q).
\end{equation}
Restricted Yoneda identifies $\Pro(\fr)^{\op}$ with filtered
colimits of representables, by the Hom formula. These functors are
closed under filtered colimits. Indeed maps out of a representable
factor at a stage, with equality witnessed at a later stage, by
evaluation at its representing object. Thus \eqref{eq:proinputs}
defines a pro-object functorially in the inputs.

\begin{theorem}\label{thm:assoc}
Substitution gives canonical isomorphisms
\[
  \cJ(\mathbf M,\mathbf N)\simeq\cJ(\cJ(\mathbf M),\mathbf N)
\]
compatible with permutations and iterated substitutions. The binary
product on $\Pro(\fr)$ is symmetric and associative and has no unit.
\end{theorem}
\begin{proof}
Put $A_h=\cJ_h(\mathbf M,\mathbf N)$ and
$B_h=\cJ_h(\cJ_h(\mathbf M),\mathbf N)$. The diagonal cutoffs
are cofinal since the inner transition maps preserve coefficient
frames. Let $s_h:A_{2h}\to B_h$ be \eqref{eq:compose} and
$t_h:B_h\to A_h$ the map from Lemma~\ref{lem:curry}. Then
\[
 t_hs_h=\pi^A_{2h,h},\qquad s_ht_{2h}=\pi^B_{2h,h},
\]
where $\pi$ denotes truncation. The first identity follows by
substituting $s=\sum_i\la_i$ back into the operation of order $h$.
For the second, $t_{2h}$ reads off the
coefficient of $\la_{<m}^\alpha(s,\tau_{<n})^\beta$ in the re-expanded
operation on $A_{2h}$. Applying $s_h$ returns the outer coefficient
on the corresponding inner generator for $|\alpha|,|\beta|\le h$,
and zero otherwise. These are precisely the transition maps, even
when the generators satisfy relations.

Substitution adds variables in each block. Both pentagon composites
and the symmetry diagrams therefore agree on the universal
coefficients. For pro-inputs take the iterated filtered colimits
in \eqref{eq:proinputs}. Finally for the trivial module $U=\C$
with zero translation, $\la_1$ kills every value in $Q[\la_1]$ of
a binary operation with first input $U$. Thus $\cJ(U,V)=0$ for
every pro-object $V$, ruling out a unit.
\end{proof}

The unit in Theorem~\ref{thm:mono} is precisely $U$. The map
\eqref{eq:compose} need not be invertible at fixed orders. For
three rank-one factors \eqref{eq:modules} and $k=l=1$, its source
has rank six by \eqref{eq:virdual} below, and its target has rank at
most four since the inner coefficient frame has dimension at most
two and the remaining factor has a one-dimensional frame.

\section{Conformal duality and the centralizer of the universal product}\label{sec:comparison}
The transpose in Theorem~\ref{thm:jets} pairs finite-dimensional
homogeneous pieces. The comparison of $F_k$ with $\cJ_k$ uses
duality over the translation ring $H$. For the Virasoro modules
in \eqref{eq:modules}, composing the two dualities identifies the
endomorphism algebra of the universal product with a jet centralizer.

\subsection{Duality over the translation ring}
For an $H$-free module of finite rank, the conformal dual $M^\vee$ consists
of linear functionals $f_z:M\to\C[z]$ satisfying $f_z(\pp u)=z f_z(u)$.
Translation and the conformal action are given by
\begin{equation}\label{eq:dual}
 (\pp f)_z=-z f_z,\qquad (a_\mu f)_z(u)=-f_{z-\mu}(a_\mu u).
\end{equation}
Substitution verifies the two sesquilinearity rules. The two successive
actions evaluated at $z$ give the reversed products on $u$ evaluated at
$z-\mu-\nu$, so their difference gives the dual Jacobi identity.
In dual bases an action matrix $B(\pp,\mu)$ goes to
$-B(-\pp-\mu,\mu)^{\mathsf t}$. The bidual isomorphism sends $u$ to $f\mapsto f_{-z}(u)$.

\begin{theorem}\label{thm:dual}
For frames spanned by $H$-bases set $G_k=F_k(M_1^\vee,\ldots,M_r^\vee)$
using the dual frames. There are canonical isomorphisms
\begin{equation}\label{eq:comparison}
 \cJ_k/\operatorname{tor}_H\cJ_k\simeq(\core_R G_k)^\vee,\qquad
 \cJ_k\simeq G_k^\vee\quad\text{if }G_k\text{ is stable}.
\end{equation}
They respect permutations with the contragredient convention.
\end{theorem}
\begin{proof}
Write $G=\bigotimes_i M_i^\vee$ with translation $T$. Before imposing
\eqref{eq:multi2}, the maps of order at most $k$ correspond bijectively to
elements of
\[
      (Q\ot G_k)/(\pp_Q+T)(Q\ot G_k).
\]
To see this, evaluate a tensor $q\ot f_1\ot\cdots\ot f_r$ as
$q\prod_i(f_i)_{-\la_i}(u_i)$. Then $\pp_i$ on $G$ acts by $\la_i$.
Eliminating $\pp_r$ gives a basis of $G$ over $\C[T]$ indexed by dual basis
tuples and monomials in the first $r-1$ translations. The degree cutoff
selects a subset of this basis, hence an $H$-direct summand. This proves the
bijection even if $Q$ has torsion. By \eqref{eq:dual}, equation~\eqref{eq:multi2}
says exactly that the diagonal action on the tensor vanishes modulo
$\pp_Q+T+\mu$ in $(Q\ot G)[\mu]$.

If $G_k$ is stable, write $a_\mu g_j=\sum_i B_{ij}(T,\mu)g_i$ in a basis
of $G_k$. For a tensor $\sum_j q_j\ot g_j$ the last condition reads
\[
   a_\mu q_i=-\sum_j B_{ij}(-\pp_Q-\mu,\mu)q_j .
\]
This says that $g_i^\vee\mapsto q_i$ defines a morphism
$G_k^\vee\to Q$.

For general $G_k$, suppose first that $Q$ is finite free.
Writing a tensor as $\sum_j u_j\ot h_j$ for an $H$-basis
$(u_j)$ of $Q$, and $a_\mu u_j=\sum_i A_{ij}(\pp_Q,\mu)u_i$,
we obtain
\[
 a_\mu h_i=-\sum_j A_{ij}(-T-\mu,\mu)h_j .
\]
Thus $u_i^\vee\mapsto h_i$ is a map $Q^\vee\to G$ with image in
$G_k$. Its image is stable, hence contained in $\core_R G_k$, which
is finite free over the PID $H$. Conversely, every such map satisfies
the displayed equation and recovers the original tensor condition.
By biduality, $(\core_R G_k)^\vee$ represents the functor on finite
free targets. If $p(\pp)v=0$ with $p\ne0$, comparison of highest
coefficients in $p(\pp+\mu)a_\mu v=0$ gives $a_\mu v=0$. The torsion
is therefore a submodule. Every map from $\cJ_k$ to a free module
kills torsion, so its torsion-free quotient represents the same
functor. Uniqueness gives the first isomorphism.

Evaluation commutes with relabelling the slots. For $\ell\ge k$, a coefficient tensor of order
at most $k$ is viewed at order $\ell$ by the inclusion $G_k\subseteq G_\ell$.
In particular, when both spaces are stable the transition
$\cJ_\ell\to\cJ_k$ is the conformal dual of this inclusion.
\end{proof}

\begin{example}\label{ex:torsion}
For the abelian conformal algebra $Ha$ take $M_i=Hu_i\oplus Hv_i$ with
$a_\mu u_1=(\pp+\mu)^2v_1$, $a_\mu u_2=-\pp^2v_2$ and $a_\mu v_i=0$.
All double actions vanish. At order zero put $p_{xy}=I_\la(x_1,y_2)$
for $x,y\in\{u,v\}$. The mixed equations read
\[
 a_\mu p_{uv}=\la^2p_{vv},\qquad
 a_\mu p_{vu}=-(\pp_Q+\la)^2 p_{vv}.
\]
The left sides are independent of $\la$, so $p_{vv}=0$, and
\[
 a_\mu p_{uu}=\la^2p_{vu}-(\pp_Q+\la)^2p_{uv}.
\]
The coefficients of $\la^2$ and $\la$ give $p_{vu}=p_{uv}=q$
and $2\pp_Qq=0$. The constant term then gives $a_\mu p_{uu}=0$.
These conditions suffice by substitution and give
$\cJ_0=Hp_{uu}\oplus(H/(\pp))q$ with zero action. In particular
$q$ may be any nonzero generator of the zero-action target $H/(\pp)$
when $p_{uu}=0$. Every morphism to a free target kills the second summand.
\end{example}

\subsection{Actions affine in translation}\label{sec:symbols}
Assume $r\ge2$ and $M_i=H\ot W_i$ with $0<\dim W_i<\infty$.
Use the basis frames $W_i$. Suppose that for $a\in R$, $v\in W_i$,
\begin{equation}\label{eq:affine}
 a_\mu v=\chi_i(a;\mu)\pp v+B_i(a;\mu)v,\qquad
 \chi_i(a;\mu)\in\C[\mu],\quad B_i(a;\mu)\in(\End_\C W_i)[\mu].
\end{equation}
The scalar $\chi_i(a;\mu)$ may vanish. We assume that the matrices
satisfy the module identities.

\begin{theorem}\label{thm:affine}
If two $\chi_i$ differ, every polynomial intertwiner vanishes
regardless of the target. If all $\chi_i$ coincide, then $\cJ_k$ is free over
$H$ and
\[
 \cJ_k\simeq F_k(M_1^\vee,\ldots,M_r^\vee)^\vee,\qquad
 \rank_H\cJ_k=\binom{k+r-1}{r-1}\prod_i\dim W_i.
\]
In the second case no single universal polynomial operation exists,
even when tested only on finite targets.
\end{theorem}
\begin{proof}
Suppose $I$ is nonzero. Eliminate $\la_r$ and let $m$ be the largest
degree of its values on basis tuples. Choose a tuple $\vv$ attaining
this degree and denote the top form of its value by $P$.
In \eqref{eq:multi2} count the degree in $\la_1,\ldots,\la_{r-1}$
only. The left side and all terms from $B_i$ have degree at most
$m$. Shifting an argument by $\mu$ leaves the top form unchanged.
By \eqref{eq:multi1} the contribution from the derivative in slot
$i$ involves $-(\la_i+\mu)$. In the last slot this becomes
$\pp_Q+\sum_{j<r}\la_j$. Thus the equation in degree $m+1$ is
\[
 \left(\sum_{i<r}(\chi_r(a;\mu)-\chi_i(a;\mu))\la_i\right)P=0.
\]
A nonzero scalar polynomial acts injectively on polynomials with
coefficients in the vector space $Q$. Hence the symbols agree for
every $a$, including when $Q$ has $H$-torsion.

Now let $\chi$ be the common coefficient. The action matrix on the
dual basis is $\chi(a;\mu)(\pp+\mu)-B_i(a;\mu)^{\mathsf t}$ by
\eqref{eq:dual}. For $j\le k$ take the span of dual basis vectors
and their translates through order $j$. The residual action after
subtracting $\chi(a;\mu)\pp$ preserves this space, since
$(\pp+\mu)^l\pp-\pp^{l+1}$ has $\pp$-degree at most $l$.
The dual truncation is therefore stable by Theorem~\ref{thm:mono}.
The isomorphism follows from Theorem~\ref{thm:dual}, and elimination
of the last translation gives the rank formula. Since the ranks
increase strictly with $k$, Proposition~\ref{prop:single} rules out
a single universal operation.
\end{proof}

\subsection{Current modules}
For a finite-dimensional Lie algebra $\mathfrak g$ take the current
conformal algebra $H\ot\mathfrak g$, with $[a_\mu b]=[a,b]$ on
$\mathfrak g$. A finite-dimensional $\mathfrak g$-module $W_i$ gives a
module $H\ot W_i$ by $a_\mu v=a v$ on its generating space. Here
$\chi_i=0$, so Theorem~\ref{thm:affine} gives
\[
 \cJ_k\simeq
 \bigoplus_{\substack{\alpha\in\mathbb N^{r-1}\\|\alpha|\le k}}
 H\ot (W_1\ot\cdots\ot W_r)
 \quad\text{as $H$-modules}.
\]
Translation shifts couple the different summands. Write the universal
intertwiner on a basis tuple as $\sum_\alpha\la^\alpha w_\alpha(\vv)$,
with $w_\beta=0$ for $|\beta|>k$.
Comparing coefficients in \eqref{eq:multi2} yields for $a\in\mathfrak g$
\[
 a_\mu w_\alpha(\vv)=
 \sum_{i=1}^r w_\alpha(a^{(i)}\vv)+
 \sum_{i<r}\sum_{l=1}^{k-|\alpha|}
 \binom{\alpha_i+l}{l}\mu^l w_{\alpha+l e_i}(a^{(i)}\vv),
\]
where $a^{(i)}$ acts in slot $i$. The formula follows by expanding
$(\la_i+\mu)^{\alpha_i+l}$ for $i<r$. The last slot introduces no shift
after elimination.

\subsection{Virasoro modules}
Mixing a free zero-action module with an active factor
\eqref{eq:modules} gives different coefficients of $\pp$ for $L$.
All operations therefore vanish. If all factors are active, their
coefficients of $\pp$ agree, even for $d_i=0$.

In the dual basis, \eqref{eq:modules} gives $M_{d,a}^\vee=M_{1-d,-a}$.
Theorem~\ref{thm:affine} therefore gives, for every $k$,
\begin{equation}\label{eq:virdual}
 \cJ_k(M_{d_i,a_i}:1\le i\le r)
 \simeq F_k(M_{1-d_i,-a_i}:1\le i\le r)^\vee .
\end{equation}
In particular its endomorphism algebra is the opposite of the
endomorphism algebra of the truncation with reflected parameters.
For instance, $F_0\simeq M_{D,A}$ on the original inputs, whereas
$\cJ_0\simeq M_{D+1-r,A}$ by applying duality to $M_{r-D,-A}$.

\begin{example}
For $r=2$ and $k=1$, write
$I_\la(v_1,v_2)=w_0+(\la-a_1)w_1$. Comparing coefficients in
\eqref{eq:multi2} gives, with $X=\pp+A$,
\[
 \begin{aligned}
 L_\mu w_0&=(X+(D-1)\mu)w_0+(d_1-1)\mu^2 w_1,\\
 L_\mu w_1&=(X+(D-2)\mu)w_1 .
 \end{aligned}
\]
Changing the lift $w_0$ to $w_0+cXw_1$ adds $c(D-2)$ to the
coefficient of $\mu^2 w_1$, by sesquilinearity. Thus for $D\ne2$
one can remove this term, whereas for $D=2$ and $d_1\ne1$ it persists.
Indeed any splitting must send the quotient generator to
$w_0+f(X)w_1$, and the coefficient of $\mu$ gives $Xf'(X)=f(X)$.
This forces $f(X)=cX$.
\end{example}

\begin{corollary}\label{cor:unbounded}
For the rank-one family \eqref{eq:modules} and $r\ge2$, a universal polynomial
intertwiner without a degree bound does not exist, even if only finite target
modules are tested.
\end{corollary}
\begin{proof}
The basis calculation in Theorem~\ref{thm:dual} identifies the universal
polynomial with the sum of basis monomials times their dual generators.
It has degree exactly $k$ on the generator tuple, for every $k$.
Any single polynomial evaluated on that tuple has some finite degree $m$.
Postcomposition by a module map cannot increase it. Taking $k>m$ contradicts
universality.
\end{proof}

\subsection{Natural operations on polynomial intertwiners}
For $\mathbf M=(M_{d_i,a_i})_{i=1}^r$ and
$\mathbf N=(M_{e_j,b_j})_{j=1}^s$, $r,s\ge2$, use the generator
lines and write $I_{\mathbf M}$ for the functor
$Q\mapsto\cI(\mathbf M;Q)$ on finite $\Vir$-modules. Write
$I_{\mathbf M,k}$ for its part of order at most $k$ and set
$I_{\mathbf M,k}=0$ for $k<0$. We consider linear natural
transformations in the target. Put
\[
 \alpha_i=1-d_i,\quad \beta_j=1-e_j,\quad
 A=\sum_i a_i,\quad B=\sum_j b_j,\quad
 h=\sum_i\alpha_i-\sum_j\beta_j .
\]
\begin{theorem}\label{thm:nat}
If $A\ne B$ or $h\notin\mathbb Z$, there are no nonzero natural
transformations $I_{\mathbf M}\to I_{\mathbf N}$. Otherwise
\[
 \operatorname{Nat}(I_{\mathbf M},I_{\mathbf N})
 \simeq\Hom_{\Wit}(\Q_{\boldsymbol\beta},\Q_{\boldsymbol\alpha}).
\]
Every such transformation sends $I_{\mathbf M,k}$ into
$I_{\mathbf N,k+h}$. For $k\ge0$ and $k+h\ge\bnd_s$ restriction gives
an isomorphism
\[
 \operatorname{Nat}(I_{\mathbf M},I_{\mathbf N})
 \xrightarrow{\ \sim\ }
 \operatorname{Nat}(I_{\mathbf M,k},I_{\mathbf N,k+h}).
\]
\end{theorem}
\begin{proof}
Write $G_{\mathbf M,k}=F_k(M_{\alpha_i,-a_i}:1\le i\le r)$ and
$G_{\mathbf M}=\bigcup_kG_{\mathbf M,k}$, and similarly for $\mathbf N$.
By Theorem~\ref{thm:pro}, Yoneda and \eqref{eq:virdual}, the space on the
left of the first isomorphism is
\begin{align*}
 \Hom_{\Pro(\fr)}(\cJ(\mathbf N),\cJ(\mathbf M))
 &\simeq\varprojlim_k\varinjlim_l
 \Hom_{\Vir}(G_{\mathbf M,k},G_{\mathbf N,l})\\
 &\simeq\Hom_{\Vir}(G_{\mathbf M},G_{\mathbf N}).
\end{align*}
Here $\fr$ is the category of finite $\Vir$-modules. Each source
$G_{\mathbf M,k}$ is finitely generated over $H$, so its image
lies in a single target stage. Compatible maps on the union glue.

A nonzero map $U$ in the last space intertwines translation $T$ and
the constant action coefficients $T-A,T-B$, forcing $A=B$.
By \eqref{eq:expand} it shifts ordinary degree by $h$, necessarily
an integer. Graded transposition gives precisely the indicated
$\Wit$-maps, in reverse order. Conversely, the Euler operators force
the opposite shift on every such $\Wit$-map. Its transpose
intertwines all coefficients and hence also translation since $A=B$.
The generators of $G_{\mathbf M,k}$ have degrees at most $k$, so
$U(G_{\mathbf M,k})\subseteq G_{\mathbf N,k+h}$, interpreted as
zero for negative indices. This proves the order estimate.

For $k+h\ge0$ the same two transpositions at finite levels identify
the restricted natural transformations with
$\Hom_{\Wit}(J_{k+h}(\boldsymbol\beta),J_k(\boldsymbol\alpha))$.
Restriction corresponds to descent. In Theorem~\ref{thm:stab} the
source length is $s$, the shift is $-h$, and $k=(k+h)-h$, so the
ideal condition holds for every full map. The asserted bound follows.
\end{proof}

\begin{corollary}\label{cor:detect}
Suppose $A=B$, $s\le r$ and all $d_i\ne1$. Natural transformations
vanish unless $s=r$ and $\boldsymbol\beta^+$ is a permutation of
$\boldsymbol\alpha$. In the latter case let
$n_c=\#\{i:\alpha_i=c\}$. The least order $k$ at which restriction
to $I_{\mathbf M,k}$ is injective on natural transformations is
$\sum_c\binom{n_c}{2}$.
\end{corollary}
\begin{proof}
Theorem~\ref{main:B} gives the basis $\sigma\partial_Z$ with
$Z=\{j:e_j=1\}$ and $\sigma\boldsymbol\beta^+=\boldsymbol\alpha$.
After transposition these are inverse permutations followed by
multiplication by $\prod_{j\in Z}z'_j$ in the shifted target variables.
The multiplier is injective. Removing it and one fixed permutation,
the question is faithfulness of the group algebra of
$\prod_c S_{n_c}$ on $G_{\mathbf M,k}$, by the finite-level Yoneda
identification. Below the stated order the product of the block
alternators kills all generators, since its values are divisible by
the product of the block Vandermonde determinants. It commutes with
the total translation. At that order a monomial with exponents
$0,\ldots,n_c-1$ in each block has a free orbit of distinct monomials,
which spans the regular representation.
\end{proof}

For example, take $\mathbf M=(M_{0,a},M_{d,b})$ and
$\mathbf N=(M_{1,a},M_{d,b})$, $d\ne0,1$. The space of natural
transformations is a line. Precomposition in the first slot by
$M_{1,a}\to M_{0,a}$, $v_1\mapsto(\pp+a)v_0$, multiplies the value
on generators by $a-\la$. It raises the order of every nonzero
operation by one, attaining the bound in Theorem~\ref{thm:nat}.

\begin{proof}[Proof of Theorem~\ref{main:F}]
Take $\mathbf N=\mathbf M$. The rank follows from \eqref{eq:rank}
and \eqref{eq:virdual}. At each level, conformal duality and graded
transposition give
\begin{equation}\label{eq:two-duals}
 \End_{\Vir}\cJ_k(\mathbf M)
 \simeq(\End_{\Vir}G_{\mathbf M,k})^{\op}
 \simeq\mathscr E_k(\boldsymbol\alpha).
\end{equation}
Both reverse composition. For $l\ge k$ every map
$G_{\mathbf M,k}\to G_{\mathbf M,l}$ takes values in $G_{\mathbf M,k}$
by the degree argument above with $h=0$. Dually every map
$\cJ_l\to\cJ_k$ factors uniquely through the transition
$\cJ_l\twoheadrightarrow\cJ_k$. Thus pro-endomorphisms are precisely
compatible families of level endomorphisms with componentwise
composition. Their inverse limit under \eqref{eq:two-duals} is
$\mathscr E_\infty(\boldsymbol\alpha)$ by Theorem~\ref{main:A}.
Projection is descent, giving the exact threshold. Passing further
to natural endomorphisms reverses composition once more by Yoneda.
\end{proof}

\subsection{One-sided Schur--Weyl-type duality}
Take $r\ge2$ copies of $M_{d,a}$ and write $U_k=F_k$ or $\cJ_k$.
Let $\mathcal A(U_k)$ be generated by translation and the coefficients
of $L_\la$, and $\mathcal B(U_k)$ the image of $\C[S_r]$.

\begin{theorem}\label{cor:reflected}
Put $d_*=d$ for $F_k$ and $d_*=1-d$ for $\cJ_k$.
The group algebra acts faithfully exactly for $k\ge\cb$.
For $k\ge K_r(d_*)$ we have
$\mathcal A(U_k)'=\mathcal B(U_k)\simeq\C[S_r]$, with sharp
threshold. If $d_*=0$, then $K_r(d_*)=\infty$. For every $k\ge2$,
$\overline{\mathcal A(U_k)}\subsetneq\mathcal B(U_k)'$.

In the indicated stable range, set
$U_{\gamma,k}=\Hom_{S_r}(S^\gamma,U_k)$ for $\gamma\vdash r$.
Then
\[
 \Hom_{\Vir}(U_{\gamma,k},U_{\nu,k})\simeq
 \begin{cases}\C,&\gamma=\nu,\\0,&\gamma\ne\nu,\end{cases}
 \qquad
 \rank_H U_{\gamma,k}=[t^k]\frac{t^{b(\gamma)}}{\prod_{u\in\gamma}(1-t^{h(u)})}.
\]
Each multiplicity module is indecomposable and is reducible for
$k\ge b(\gamma)+2$, in particular throughout the stable range for $r\ge3$.
\end{theorem}
\begin{proof}
On $F_k$ transposition sends a permutation to its inverse. On $\cJ_k$
conformal duality introduces a second inversion. Thus the assertions
on faithfulness and stabilization follow from Theorems~\ref{main:E}
and~\ref{main:F}. For strictness in the reverse direction use
Proposition~\ref{prop:failure} on $F_k$. On $\cJ_k$ the action
preserves the kernel of $\cJ_k\to\cJ_0$, as does its closure.
By \eqref{eq:virdual}, as $H[S_r]$-modules we have
$\cJ_k\simeq H\ot_\C\bigoplus_{j=0}^k(\Sym^j W)^*$, where $W$ is
the standard representation. The kernel consists of the positive relative degrees.
An $S_r$-equivariant map from the invariant line in degree two onto
degree zero, extended $H$-linearly and by zero on an invariant
complement, does not preserve this kernel.

In $U_k=\bigoplus_\gamma S^\gamma\ot U_{\gamma,k}$ the group algebra
acts by the full matrix algebras on the first factors. Equality with
$\End_{\Vir}U_k$ gives the Hom formula by taking matrix entries.
Summing \eqref{eq:hook} through $k$ gives the rank for both products,
since Specht modules are self-dual. The first occurrence at
$j=b(\gamma)$ has multiplicity one. By \eqref{eq:graded} it gives a
rank-one submodule $M_{rd+j,ra}$ in the filtered case and, by duality,
a rank-one quotient $M_{rd+1-r-j,ra}$ in the representing case.
Multiplication by the invariant quadratic form on $W$ gives another
copy two degrees later. The rank-one submodule or quotient is then
proper and cannot split, since the endomorphisms are scalar.
Finally $b(\gamma)\le\cb$ and Theorem~\ref{thm:gap} applies for $r\ge3$.
\end{proof}

For $r\ge3$ and general $d$ the common threshold is $\cb+r+1$.
Thus for $r$ copies of $M_{d,a}$, order $\cb$ distinguishes all
natural endomorphisms of $I_{\mathbf M}$, but only from order
$\cb+r+1$ does every finite-order endomorphism extend uniquely
to the full functor.
At $d=1$ and $r=3$, Theorems~\ref{main:D} and~\ref{thm:threeexact}
give dimension $49$ and first stable order $10$ for the
endomorphisms of $\cJ_k$, although permutations never exhaust them.

\section*{Open questions}
\noindent\textit{Optimal uniform order.}
Put $T_r=\max_{\bd\in\C^r}\tau_r(\bd)$. Determine $T_r$ and the
asymptotics of $T_r/r^2$. Theorems~\ref{main:A} and~\ref{main:E} give
\[
 \tfrac12\le\liminf_{r\to\infty} T_r/r^2\le
 \limsup_{r\to\infty}T_r/r^2\le1.
\]

\noindent\textit{Graded characters.}
For $r\ge7$ and a general common weight, what are the multiplicities
$[\cS_j:S^\gamma]$ for $b(\gamma)+r<j\le\cb-b(\gamma')$?
Which relations account for the difference from \eqref{eq:fake}?

\noindent\textit{Exceptional weights.}
Can one recover $P_r$ for $r\ge4$ from the generators and relations
of the source types that contribute extra endomorphisms? Is
$K_r(\D)-\cb-r-1$ bounded independently of $r\ge3$ and $\D\ne0$?

\noindent\textit{Higher homology.}
Put $b_q(r)=\sup\{j:H_q(L,\Q_{\bd})_j\ne0\text{ for some }\bd\in\C^r\}$.
The finiteness theorem of \cite[Theorem 5.1]{FKK} concerns a fixed
module. For $q\ge2$, can one bound $b_q(r)$ uniformly in the weights?
In particular, does the quadratic bound $b_q(r)=O_q(r^2)$ suggested
by \eqref{eq:twobounds} hold?

\section*{Declarations}
\noindent\textit{Funding.} Yucai Su was supported in part by the National Natural
Science Foundation of China (Grant No.~12671036).

\noindent\textit{Data and code availability.} The supplementary material includes
the source code and exact outputs for Theorems~\ref{thm:harmonic}
and~\ref{thm:threeexact}. No external datasets were used.

\noindent\textit{Use of generative AI.} OpenAI's ChatGPT was used to explore mathematical
arguments, draft and revise proofs, prepare and test the verification programs,
edit the English and typeset the manuscript in \LaTeX.

\end{document}